\documentclass[12pt,a4paper]{amsart}
\usepackage{amsfonts,amsmath,amssymb}
\usepackage{hyperref}
\usepackage{latexsym,fullpage,amsfonts,amssymb,amsmath,amscd,graphics,epic}
\usepackage[all]{xy}
\usepackage{amssymb,amsbsy,amsthm,amsxtra}
\usepackage[usenames]{color}
\usepackage{amscd}
\usepackage{amsthm}
\usepackage{amsfonts}
\usepackage{amssymb}
\usepackage{mathrsfs,comment}
\usepackage{url}
\usepackage{bbm}
\usepackage{wasysym}
\usepackage{enumitem}
\usepackage{framed}
\usepackage{nicematrix}
\usepackage{setspace}
\usepackage[normalem]{ulem}

\usepackage[capitalise]{cleveref}

\usepackage{ytableau}%
\ytableausetup{smalltableaux} 
\usepackage{dynkin-diagrams}

\usepackage[style=alphabetic, backend=biber, url=false, doi=false]{biblatex}
\usepackage{ctable}

\usepackage{float}

\theoremstyle{plain}
\newtheorem*{theorem*}{Theorem}
\newtheorem*{remark*}{Remark}
\newtheorem*{example*}{Example}
\newtheorem{lemma}{Lemma}[subsection]
\newtheorem{proposition}[lemma]{Proposition}
\newtheorem{corollary}[lemma]{Corollary}
\newtheorem{theorem}[lemma]{Theorem}

\newtheorem*{conjecture*}{Conjecture}

\newtheorem{prop}[lemma]{Proposition}

\newtheorem{introthm}{Theorem}

\newtheorem*{definition*}{Definition}

\theoremstyle{definition}
\newtheorem{definition}[lemma]{Definition}

\newtheorem{example}[lemma]{Example}

\theoremstyle{remark}
\newtheorem{remark}[lemma]{Remark}

\newtheorem{notation}[lemma]{Notation}

\newcommand{\Hom}{\operatorname{Hom}}

\newcommand{\triv}{{\mathbbm 1}}

\newcommand{\id}{\operatorname{Id}}

\renewcommand{\Im}{\operatorname{Im}}

\newcommand{\rk}{{\operatorname{rk}}}
\newcommand{\End}{\operatorname{End}}

\newcommand{\sdim}{\operatorname{sdim}}

\newcommand{\C}{{\mathbb C}}
\newcommand{\Z}{{\mathbb Z}}

\newcommand{\tr}{\mathrm{tr}}
\newcommand{\str}{\mathrm{str}}

\newcommand{\eps}{{\varepsilon}}

\newcommand{\g}{{\mathfrak g}}
\newcommand{\gl}{{\mathfrak{gl}}}
\renewcommand{\sl}{{\mathfrak{sl}}}
\newcommand{\psl}{{\mathfrak{psl}}}
\newcommand{\osp}{{\mathfrak{osp}}}

\newcommand{\p}{\mathfrak{p}}
\newcommand{\q}{\mathfrak{q}}
\newcommand{\s}{\mathfrak{s}}
\newcommand{\h}{\mathfrak{h}}

\newcommand{\Lie}{\operatorname{Lie}}
\newcommand{\ad}{\operatorname{ad}}

\newcommand{\sVect}{\mathtt{sVect}}

\newcommand{\G}{\mathbb{G}_a}

\def\quotient#1#2{%
    \raise1ex\hbox{$#1$}\Big/\lower1ex\hbox{$#2$}%
}

\begin{document}

\date{\today}
\title{Four flavors of nilpotent orbits in quasi-reductive Lie superalgebras}
\author{Inna Entova-Aizenbud, Vera Serganova}

\begin{abstract}
 We study four different notions of nilpotency of odd elements in quasi-reductive Lie superalgebras; these are Lie superalgebras associated with algebraic supergroups $G$ whose underlying algebraic group $G_{\bar 0}$ is reductive. The four nilpotency notions for an odd element $x$ are: 
 
 (1) $x$ is $\mathrm{ad}$-nilpotent, 
 
 (2) the closure of the $G_{\bar 0}$-orbit of $x$ contains zero, 
 
 (3) the $G_{\bar 0}$-orbit of $x$ is conical, 
 
 (4) $x$ satisfies a super Jacobson-Morozov lemma.

 We explain the relations between the four notions. Unlike the situation in a semisimple Lie algebra, these notions do not necessarily coincide in a quasi-reductive Lie superalgebra, but we show that notions (1)-(3) coincide in all simple quasi-reductive Lie superalgebras except $\mathfrak{psl}(n|n),~\mathfrak{spe}(n), ~\mathfrak{psq}(2n)$. 

 {We then} investigate the finiteness of the number of $G_{\bar 0}$-orbits of $\mathrm{ad}$-nilpotent odd elements in $\mathrm{Lie}(G)$. We connect this to the finiteness of the fibers of the map $\mathrm{Lie}(G)_{\bar 1}/G_{\bar 0}\to\mathrm{Lie}(G)_{\bar 0}/G_{\bar 0}$ given by $x\mapsto [x,x]$. Finally, we establish this finiteness for any simple quasi-reductive supergroup except $PSL(n|n),~{SPe(n)}$ {and} $PSQ(2n)$. 
\end{abstract}


\maketitle
\setcounter{tocdepth}{1}
\tableofcontents

\section{Introduction}\label{intro}
\subsection{}
An important question in invariant theory of algebraic groups is the finiteness of the number of orbits in a given action of an algebraic group. Over a field of characteristic zero, in the special case when a semisimple group acts on the nilpotent cone of its Lie algebra, the answer is positive and goes back to Dynkin and Kostant. 

In this paper we consider related questions for quasi-reductive algebraic supergroups.

An algebraic supergroup $G$ is called {\it quasi-reductive} if its underlying algebraic group $G_{\bar{0}}$ is reductive. 
A Lie superalgebra $\mathfrak{g} = \mathfrak{g}_{\bar{0}} \oplus \mathfrak{g}_{\bar 1}$ is {\it quasi-reductive} if its even part $\mathfrak{g}_{\bar{0}}$ is reductive and $\mathfrak{g}_{\bar{0}}$ acts semisimply on $\mathfrak{g}_{\bar 1}$. Examples of such structures include the classical families $\mathfrak{gl}(m|n)$, $\mathfrak{osp}(m|2n)$, the exceptional Lie superalgebras and the strange Lie superalgebras $\mathfrak{pe}(n)$ and $\mathfrak{q}(n)$.

Let $G$ be a quasi-reductive supergroup and $\g:=\mathrm{Lie}~G$ its Lie superalgebra. 
We examine four types of nilpotency of odd elements in $\g$:
\begin{definition*}
   Let $x\in \g_{\bar 1}$, and denote by $G_{\bar 0}.x$ the orbit of $x$ under the adjoint action of $G_{\bar{0}}$.
   \begin{itemize}
       \item We say that $x$ is \emph{$\ad$-nilpotent} if $[x,x]$ is a nilpotent element in the reductive Lie algebra $\g_{\bar 0}$ (that is, $[x,x]\in [\g_{\bar 0}, \g_{\bar 0}]$ and {$\ad_{[x,x]}\in \End(\g_{\bar 0})$} is a nilpotent operator). 
       \item We say that $x$ is \emph{nilpotent}, or \emph{geometrically nilpotent}, if $0\in \overline{G_{\bar 0}.x}$.
       \item We say that $x$ is \emph{conical} if there exists $h\in \g_{\bar 0}$ such that $[h, x]=x$ (equivalently, $G_{\bar 0}.x\cup\{0\}$ is a cone).
        \item We say that an $\ad$-nilpotent element $x\in\g_{\bar 1}$ is \emph{neat} {if it satisfies} the super Jacobson-Morozov Lemma in the sense of \cite{entova2022jacobson} (see \cref{thrm:JM}).
   \end{itemize}

The sets of $\ad$-nilpotent, geometrically nilpotent, conical and neat elements are denoted by $\mathcal{N}^{\ad}(\g_{\bar 1})$, $\mathcal{N}(\g_{\bar 1})$, $\mathcal{N}^{con}(\g_{\bar 1})$, $\g_{neat}$ respectively.
\end{definition*}

The set $\mathcal{N}(\g_{\bar 1})$ for classical quasi-reductive Lie superalgebras has been studied before in \cite{BoeKujawaNakano2010}, \cite{gruson2010cones} and in \cite{jenkins2021nilpotent}. This set is precisely the zero locus of the polynomial invariant functions; the ring of such functions $\C[\g_{\bar 1}]^{\g_{\bar 0}}$ has been described in \cite{BoeKujawaNakano2010}, and we provide an explicit list of its generators in \cref{sec:invariants}.

In a semisimple Lie algebra, the four corresponding notions of nilpotency coincide, but in the quasi-reductive Lie superalgebra world this is not the case.
   We have the following inclusions (\cref{prop:nilp_inclusions}):
    $$\g_{neat} \subseteq \mathcal{N}^{con}(\g_{\bar 1}) \subseteq \mathcal{N}(\g_{\bar 1}) \subseteq \mathcal{N}^{\ad}(\g_{\bar 1})\subseteq \g_{\bar 1}.$$

These inclusions are not necessarily equalities. In fact, $\g_{neat} \neq \mathcal{N}^{con}$ for all simple quasi-reductive Lie superalgebras of positive defect (that is, $\g$ contains non-zero self-commuting odd elements).

The remaining inclusions are not necessarily equalities either: for instance, for $n\geq 1$ we have  $\mathcal{N}(\sl(n|n)_{\bar 1}) \neq \mathcal{N}^{\ad}(\sl(n|n)_{\bar 1})$ (\cref{ex:sl_ad_nilpotent_not_nilpotent}), and $\mathcal{N}^{con}(\g_{\bar 1}) \neq \mathcal{N}(\g_{\bar 1})$ for any quasi-reductive Lie superalgebra of the form $\g=\g_{\bar 0}\oplus {\Pi V}$ where $V$ is a semisimple $\g_{\bar 0}$-module whose null-cone contains non-conical orbits (\cref{ex:nilp_vs_conical}).

Another dramatic difference with the {Lie algebra} case is the number of $G_{\bar 0}$-orbits of $\ad$-nilpotent elements in $\g$. We show that this number may be infinite, e.g. for $\g=\sl(n|n)$ with $n\geq 2$, and prove the following results:

\begin{introthm}[\cref{cor:supervisible_equivalent}, \cref{thrm:supervis_fibers_of_square}]\label{introthrm1}
 Let $G$ be a quasi-reductive supergroup and $\g:= \Lie(G)$.
Let $\kappa:\g_{\bar 1}\to\g_{\bar 0}$ be given by $x\mapsto [x,x]$ and let $\overline{\kappa}:\g_{\bar 1}/G_{\bar 0}\to \g_{\bar 0}/G_{\bar 0} $ be the map induced by $\kappa$.
 Then the following conditions are equivalent:
    \begin{itemize}
        \item The map $\overline{\kappa}$ has finite fibers.
 \item $\mathcal{N}^{\ad}(\g_{\bar 1})$ has finitely many $G_{\bar 0}$-orbits.
\item $\overline{\kappa}^{-1}(\{0\})$ is finite; that is, the \emph{self-commuting set} $\g^{\mathbf{sc}}:=\{x\in \g_{\bar 1} \;:\; [x,x]=0\} $ has finitely many $G_{\bar 0}$-orbits.
    \end{itemize} 
      
\end{introthm}

When $\g$ satisfies the above conditions, we call $\g$ {\it supervisible}. The reason for this name is that in a supervisible Lie superalgebra $\g$, the $\g_{\bar 0 }$-representation $\g_{\bar 1}$ is visible in the sense of invariant theory (the null-cone of $\g_{\bar 1}$ has finitely many $G_{\bar 0}$-orbits, see \cref{def:visibility}).

\begin{introthm}[\cref{cor:when_ad_nilpotent_is_conical}, \cref{thrm:which_simples_are_supervisible}, \cref{lem:D_2_1_a}, \cref{lem:q_n}{, \cref{lem:qred_examples_supervisible}}]\label{introthrm2}
  
 For any simple quasi-reductive Lie superalgebra $\g \neq ~\p\sl(n|n),~ \mathfrak{spe}(n), ~\mathfrak{psq}(2n)$, as well as for $\g=\gl(m|n),~ \mathfrak{pe}(n), ~\q(n),~ \s\q(n)$ and $\g= \sl(m|n)$ ($m\neq n$) we have
$$\mathcal{N}^{con}(\g_{\bar 1}) = \mathcal{N}(\g_{\bar 1})=\mathcal{N}^{\ad}(\g_{\bar 1}).$$ 
In all these cases, $\g$ is supervisible, i.e. $\mathcal{N}^{\ad}(\g_{\bar 1})$ has finitely many $G_{\bar 0}$-orbits.
\end{introthm}

What about the remaining simple quasi-reductive Lie superalgebras? 

In Sections \ref{sec:queer}, \ref{sec:sl_nil_cone}, \ref{ssec:spe} we give a full classification of conical and nilpotent orbits in $\mathfrak{psq}(2n)$, $\sl(n|n)$, $\p\sl(n|n)$ and $\mathfrak{spe}(n)$. 

We show that for $\g=\sl(n|n)$ or $\p\sl(n|n)$ with $n\geq 3$, {and} for $\g=\mathfrak{spe}(n)$ ($n=3$ or $n\geq 5$) we have $$\mathcal{N}^{con}(\g_{\bar 1}) \neq \mathcal{N}(\g_{\bar 1})\neq \mathcal{N}^{\ad}(\g_{\bar 1}).$$ For $\g=\sl(n|n)$ or $\p\sl(n|n)$ with $n=1,2$, for $\g=\mathfrak{spe}(n)$ with $n=1,2,4$ and for $\g=\mathfrak{psq}(2n)$ with $n\geq 2$ we have $$\mathcal{N}^{con}(\g_{\bar 1}) = \mathcal{N}(\g_{\bar 1})\neq \mathcal{N}^{\ad}(\g_{\bar 1}).$$ In all these cases, $\g$ is not supervisible, and we show that in these cases $\mathcal{N}^{\ad}(\g_{\bar 1})$ has infinitely many closed $G_{\bar 0}$-orbits. These results are proved in \cref{lem:q_n}, \cref{cor:sl_n_n_con_vs_geom_nilp} and \cref{cor:spe_con_vs_geom_nilp}. 

Last but not least, we return to the notion of an attractor of an odd element in a Lie superalgebra, as {defined} in \cite{ES2026balanced} (cf. \cref{notn:attractor}). This notion turns out to be an extremely powerful tool to study odd elements in Lie superalgebras. For any quasi-reductive supergroup $G$ we prove an easy but useful criterion to determine the nilpotency type of $x\in \mathcal{N}^{\ad}(\g_{\bar 1})$: we show in \cref{lem:attr_and_nilp_type} that $x$ is geometrically nilpotent, conical or neat respectively if and only if an attractor of $x$ is geometrically nilpotent, conical or zero respectively. 

\subsection{Structure of the paper}
We provide the necessary preliminaries in {\cref{sec:prelim}}. In \cref{sec:nilp_orbits}, we define the four types of nilpotency, describe the links and the differences between them, and classify conical and geometrically nilpotent orbits explicitly for all simple quasi-reductive Lie superalgebras. Additionally, in \cref{sec:attractor} we discuss the links between nilpotency types and attractors.

In \cref{sec:supervisible}, we define the notion of supervisibility and complete the proof of Theorems {\ref{introthrm1} and \ref{introthrm2}}. In \cref{sec:invariants}, we list the generators for the polynomial ring $\C[\g_{\bar 1}]^{\g_{\bar 0}}$ for simple and classical quasi-reductive Lie superalgebras $\g$. Finally, in \cref{sec:topology} we give some remarks about the closure $\overline{\mathcal{N}^{con}(\g_{\bar 1})}$ for  simple and classical quasi-reductive Lie superalgebras $\g$.
\subsection{Acknowledgments}
The authors thank D. Nakano for a motivating talk he gave at the STAR seminar, and A. Elashvili for stimulating discussions. I.E.-A. was supported by the Israel Science Foundation (grant no. 1362/23). V.S. was supported by Simons Foundation grant 346300.
\subsection{Declaration of generative AI in the manuscript preparation process}
Claude Opus 5.5 was used to compute the results in \cref{sec:invariants} and to construct the example in \cref{sec:topology}, as well as to check the paper after it was completed and to correct minor mistakes. After using this tool, the authors reviewed and edited the content as needed and take full responsibility for the content of the published article.

\section{Preliminaries}\label{sec:prelim}

\subsection{Generalities}
Our base field will be $\C$. A {\it vector superspace} is a $\mathbb{Z}/2\mathbb{Z}$-graded $\C$-vector space 
$V=V_{\bar 0}\oplus V_{\bar 1}$. For $v\in V_{\eps}$, $\eps\in  
\mathbb{Z}/2\mathbb{Z}$, the {\it parity} of $v$ is $\bar{v} := \eps$. 

The objects in the category of vector superspaces $\sVect$ are 
finite-dimensional vector superspaces and the morphisms are linear 
morphisms preserving the grading. When mentioning maps $V\to W$ between two vector superspaces, we will denote by $\Hom(V, W)$ the space of grading-preserving maps and by $\Hom^{\bullet}(V, W)$ the space of all linear maps. The latter is naturally a vector superspace in its own right and $\Hom^{\bullet}(V, W)_{\bar 0}=\Hom(V, W)$. The elements of $\Hom^{\bullet}(V, W)_{\bar 1}$ will be referred to as {\it odd maps}.

When mentioning maps $V\to W$ we will by default assume that these maps are grading-preserving, unless explicitly stated otherwise.

Let $V\in \sVect$. The (categorical) trace of an endomorphism $\phi\in \End^{\bullet}(V)$, called the {\it supertrace} of $\phi$, is given by $\str(\phi):=tr(\phi^{(0)})-tr(\phi^{(1)})$ where $\phi^{(p)}:V_{\bar p}\to V_{\bar p}$ is the corresponding component of the map $\phi$, for $p\in \{\bar 0, \bar 1\}$. The categorical dimension of $V \in \sVect$, also called the
{\it superdimension}, is defined as
$$\sdim V := \str(\id_V)=\dim V_{\bar{0}} - 
\dim V_{\bar 1}.$$ We also denote the usual dimension by $\dim V:=\dim V_{\bar{0}} + 
\dim V_{\bar 1}$.

We will denote by $\Pi$ the change of parity endofunctor on $\sVect$: namely, $\Pi \C^{m|n} \cong \C^{n|m}$.

An affine algebraic supergroup $G$ and its Lie superalgebra $\Lie(G)$ may be defined via the supercommutative Hopf superalgebra of functions on $G$. 
An alternative approach to algebraic supergroups is via Harish-Chandra pairs $(G_{\bar 0}, ~\g)$ (see \cite{masuoka2012harish}): here $\g$ is a Lie superalgebra, $G_{\bar 0}$ is an affine algebraic group with $\mathrm{Lie} ~G_{\bar 0}=\g_{\bar 0}$ and the adjoint action of $\g_{\bar 0}$ on $\g_{\bar 1}$ integrates to an action of $G_{\bar 0}$. Any algebraic supergroup $G$ defines a Harish-Chandra pair $(G_{\bar 0}, ~\g)$, with the algebraic group $G_{\bar 0}$ {}defined as the group of the $\C$-points of $G$, and called the {\it underlying algebraic group} of $G$. The category of affine algebraic supergroups is equivalent to the category of Harish-Chandra pairs.

\begin{definition}
 An affine supergroup $G$ is called {\it quasi-reductive} if $G_{\bar{0}}$ is reductive\footnote{By a reductive algebraic group we mean an algebraic group whose finite-dimensional (rational) representations form a semisimple category.}. 
\end{definition}
We will always assume that our $G_{\bar 0}$ is connected\footnote{We will write $OSp(m|2n)$ for the supergroup whose underlying algebraic group is connected; this supergroup is often denoted $SOSp(m|2n)$.}.
\begin{notation}
    For any $a\in \g$, we will denote by $\mathfrak{c}_{\g}(a):=\ker \ad_a\rvert_{\g_{\bar 0}}$ the centralizer of $a$ in $\g_{\bar 0}$, and by $G_{\bar 0}.a$ its orbit under the adjoint action of $G_{\bar 0}$. 
\end{notation}

\subsection{Simple Lie superalgebras}\label{ssec:classical_list}
The superalgebras below are examples of quasi-reductive Lie superalgebras corresponding to quasi-reductive Lie supergroups: 

\begin{itemize}
\item $\gl(m|n)=\End^{\bullet}(\C^{m|n})$ with $[A', A'']={A'A''}-(-1)^{\overline{A'}~\overline{A''}}A''A'$ for homogeneous $A', A''\in \End^{\bullet}(\C^{m|n})$. We define $\sl(m|n)=\{A\in \gl(m|n)~|~\str(A)=0\}$.
\item Let $B\in \Hom^{\bullet}(S^2\C^{m|n'}, \C)$ be a non-degenerate (homogeneous) symmetric form on $\C^{m|{n'}}$. Let $\g$ be the Lie sub-superalgebra of $\gl(m|{n'})$ preserving this form. If $\overline{B}=\bar{0}$ then $n'= 2n\in 2\Z$ and $\g$ is called the orthosymplectic Lie superalgebra $\osp(m|2n)$. If $\overline{B}=\bar{1}$ then $n'= m$ and $\g$ is called the periplectic Lie superalgebra $\mathfrak{pe}{(m)}$. 
\item  $\q(n)\subset \gl(n|n)$ is the Lie sub-superalgebra centralizing the parity-switching involutive isomorphism $ \C^{n|n}\to \C^{n|n}$. The Lie sub-superalgebra $\mathfrak{sq}(n)=[\mathfrak{q}(n), \mathfrak{q}(n)]\subset \q(n)$ has $\mathfrak{sq}(n)_{\bar 0} =\gl_n$,  $\mathfrak{sq}(n)_{\bar 1} =\sl_n$.
    \item $\p\gl(m|n)$, $\p\sl(n|n)$, $\mathfrak{pq}(n)$ and $\mathfrak{psq}(n)$ are the respective quotients of $\gl(m|n)$, $\sl(n|n)$, $\mathfrak{q}(n)$ and $\mathfrak{sq}(n)$ by their $1$-dimensional centers and $\mathfrak{spe}(n) :=\mathfrak{pe}(n)\cap \sl(n|n)$. 
\end{itemize}

The classification of simple quasi-reductive Lie superalgebras can be derived from \cite{kac1977lie} and \cite{serganova2011quasireductive}. These are:
\begin{itemize}
\item Simple finite-dimensional Lie algebras,
    \item $\sl(m|n)$ (for $m\neq n$, $m, n\in\Z_{\geq 1}$), $\p\sl(n|n)$ ($n\in\Z_{\geq {2}}$), $\osp(m|2n)$ ($m, n\in\Z_{\geq 1}$),
    \item Exceptional Lie superalgebras ${D(2|1; a)},\; F(1,3), \;G(1,2)$ with $a\neq 0, {-1}$ (see  \cite{kac1977lie} for explicit constructions),
    \item Strange Lie superalgebras $\mathfrak{spe}(n)$, $\mathfrak{psq}(n)$ ($n\in\Z_{\geq {3}}$).
\end{itemize}

\subsection{Neat operators}\label{sec:neat}

The supergroup $OSp(1|2)$ is the group superscheme in $\sVect$ of 
automorphisms of the space $\C^{1|2}$ respecting a fixed symmetric 
non-degenerate even form and having Berezinian 
$1$ (so $OSp(1|2)$ is a connected group in our convention).

We have: $OSp(1|2)_{\bar 0} = SL_2$ and the Lie superalgebra $\osp(1|2) = \mathrm{Lie}(OSp(1|2))$ is $(3|2)$-dimensional. Here $\osp(1|2)_{\bar 0}$ is isomorphic to $\mathfrak{sl}_2$ and $\osp(1|2)_{\bar 1}$ is isomorphic to the standard $2$-dimensional $\mathfrak{sl}_2$-representation.

Let $\G^{(1|1)}$ be the $(1|1)$-dimensional additive algebraic supergroup with 
$\left(\G^{(1|1)}\right)_{\bar{0}}$ being the $1$-dimensional additive group. The corresponding 
$(1|1)$-dimensional Lie superalgebra $\g_a^{(1|1)}:=\Lie(\G^{(1|1)})$ has a basis $([x,x], x)$, where $x \neq 0$ is 
an odd element with $[x,[x,x]]=0$. This defines 
a Harish-Chandra pair and hence an algebraic supergroup. 

For any algebraic supergroup $G$, an odd $\ad$-nilpotent element $x\in \mathrm{Lie} (G)_{\bar 1}$ defines a homomorphism $\G^{(1|1)} \to G$. In particular, we have an inclusion $\G^{(1|1)}\hookrightarrow  OSp(1|2)$.

We denote by $h$ the generator of the Cartan subalgebra in $\osp(1|2)_{\bar 0}$, such that $[h,x]=-x$ for the above element $x\in \osp(1|2)_{\bar 1}$.

The definition below was given in \cite{entova2022jacobson}.
\begin{definition}\label{def:neat_operator}
 Let $V$ be a vector superspace, and $x \in {\End^{\bullet}(V)_{\bar 1}}$ an odd nilpotent operator. The element $x$ defines an action of $\mathbb{G}_a^{(1|1)}$ on $V$. 
 
 The element $x$ acts {\it neatly} on $V$ if all indecomposable $\mathbb{G}_a^{(1|1)}$-summands of $V$ have non-zero (super) dimension.
\end{definition}

The condition that $x$ is neat can also be presented using the Deligne filtration associated with $x$, see \cite{entova2022jacobson}.

\subsection{Attractors}
Let $G$ be a quasi-reductive supergroup and $\g:=\mathrm{Lie} (G)$. 
Let $\g^{\mathbf{sc}}:=\{x\in \g_{\bar 1} \;:\; [x,x]=0\} $ be the self-commuting cone of $\g$.

Let $x\in \mathcal{N}^{\ad}(\g_{\bar 1})$. If $f:=\frac{1}{2}[x,x]\neq 0$, we may fix an $\sl_2$-triple $(e,h,f)$ in $\g_{\bar 0}$. Let us write 
\begin{equation}\label{eq:h_eigenvectors}
x=x_0+x_{-1}+\dots+x_{-k}
\end{equation} where $[h,x_i]=ix_i$. Note that $[f,x]=0$ so $[f, x_i]=0$ for all $i$.

The following definition, in a wider generality, was given in \cite[Section 4]{ES2026balanced}.
\begin{definition}
 Let $x\in \mathcal{N}^{\ad}(\g_{\bar 1})$. If $[x,x]\neq 0$, consider the decomposition as in \eqref{eq:h_eigenvectors}. The element $x_0\in \g_{\bar 1}$ is called an {\it attractor} of $x$. If $[x,x]$ is semisimple, we say that $x$ is its own attractor.
\end{definition}
Clearly, if $x\in \mathcal{N}^{\ad}(\g_{\bar 1})$ then $x_0\in \g^{\mathbf{sc}}$ and there is usually more than one attractor for each $\ad$-nilpotent element $x$. Yet it turns out that they are all $G_{\bar 0}$-conjugate (see \cite[Lemma~4.2.1]{ES2026balanced}). As a consequence, we have the following well-defined notation:

\begin{notation}\label{notn:attractor}
  Let $x\in \mathcal{N}^{\ad}(\g_{\bar 1})$. If $[x,x]=0$, denote $att(x):=G_{\bar 0}.x$; if $[x,x]\neq 0$, denote by $att(x):={G_{\bar 0}}.x_0$ the ${G_{\bar 0}}$-orbit of the attractors of $x$. 
\end{notation}

\begin{example}\label{ex:attractor_in_gl_m_n}
    Let $\g=\gl(m|n)$ and let $x\in \mathcal{N}^{\ad}(\g_{\bar 1})$. Consider the Jordan form of the operator $x\in \End^{\bullet}({\C^{m|n}})$ (as a linear operator). Let $V_1, \ldots, V_{r}$ be $x$-invariant sub-superspaces of ${\C^{m|n}}$, each corresponding to a single Jordan block of $x$. 

    Let $x_0\in \End^{\bullet}({\C^{m|n}})$ be the operator defined as follows: 
    \begin{itemize}
        \item If $\dim V_l\notin 2\Z$ (i.e. $\sdim V_l\neq 0$), then we let $x_0\rvert_{V_l}=0$.
        \item If $\dim V_l\in 2\Z$ (i.e. $\sdim V_l=0$), let $(v_i)_{i=0}^{\dim V_l-1}$ be a Jordan basis for $V_l$, such that $xv_i=v_{i+1}$ for $0\leq i\leq \dim V_l-2$. Set $x_0.v_{2i}:=v_{2i+1}$ for any $0\leq i\leq \frac{\dim V_l}{2}-1$ and $x_0.v_{2i+1}=0$ for any $i$. 
    \end{itemize}
    Then $x_0 \in att(x)$ (see \cite[Proof of Proposition {5.3.4}]{ES2026balanced} for an explicit description of the $\sl_2$-triple $(e,h,f)$ for each Jordan block of even size; the total $\sl_2$-triple for $x$ is assembled out of these by summation).
\end{example}

We obtain {a} map
$$att: \mathcal{N}^{\ad}(\g_{\bar 1})\;\longrightarrow \; \g^{\mathbf{sc}}/G_{\bar  0}$$
sending an $\ad$-nilpotent element to the orbit of its attractors. This clearly induces a map
$$att: \mathcal{N}^{\ad}(\g_{\bar 1})/G_{\bar 0}\;\longrightarrow \; \g^{\mathbf{sc}}/G_{\bar 0}, \;\; {att(G_{\bar 0}.x)}=att(x).$$

\begin{theorem}[{{\cite[Theorem~C]{ES2026balanced}}}]\label{thrm:fin_fib}
Let $G$ be a quasi-reductive supergroup, and $\g:= \Lie(G)$.
The fibers of the map $att: \mathcal{N}^{\ad}(\g_{\bar 1})/{G_{\bar 0}}\;\rightarrow \; \g^{\mathbf{sc}}/G_{\bar 0}$ are finite.
\end{theorem}
\begin{remark}
    An attractor may be defined for any odd element in a quasi-reductive group, not just for $\ad$-nilpotent elements. The above theorem can be extended to all of $\g_{\bar 1}$, with the attractors landing in the set of homological elements in $\g$.
\end{remark}

\section{Four flavors of nilpotent orbits in quasi-reductive Lie superalgebras}\label{sec:nilp_orbits}

\subsection{Four flavors of nilpotent orbits}

\mbox{}

Let $G$ be a quasi-reductive supergroup with $\g=\Lie(G)$.

\begin{definition}\label{def:nilpotent_elements}
   Let $x\in \g_{\bar 1}$. 
   \begin{itemize}
       \item We say that $x$ is {\it $\ad$-nilpotent} if $[x,x]$ is a nilpotent element in the reductive Lie algebra $\g_{\bar 0}$ (that is, $[x,x]\in [\g_{\bar 0}, \g_{\bar 0}]$ and {$\ad_{[x,x]}\in \End(\g_{\bar 0})$} is a nilpotent operator).
       \item We say that $x$ is {\it nilpotent} (respectively, $G_{\bar 0}.x$ is a {\it nilpotent orbit}) if $0\in \overline{G_{\bar 0}.x}$.
       \item We say that $x$ is {\it conical} (respectively, $G_{\bar 0}.x$ is a {\it conical orbit}) if there exists $h\in \g_{\bar 0}$ such that $[h, x]=x$.
        \item We say that an $\ad$-nilpotent element $x\in\g_{\bar 1}$ is {\it neat} (respectively, $G_{\bar 0}.x$ is a {\it neat orbit}) if $x$ acts 
neatly in every finite-dimensional representation of $\g$ (see \cref{def:neat_operator}).
   \end{itemize}

   We denote by $\mathcal{N}^{\ad}(\g_{\bar 1})$ the set of all $\ad$-nilpotent odd elements, and by $\mathcal{N}(\g_{\bar 1})$ (or simply $\mathcal{N}$) the set of all nilpotent elements in $\g_{\bar 1}$. We also denote by $\mathcal{N}^{con}(\g_{\bar 1})$ the set of all the conical elements and by $\g_{neat}$ the set of neat elements in $\g_{\bar 1}$. 
\end{definition}

\begin{remark}
 The element $0 \in \g_{\bar 1}$ is always neat.
\end{remark}
The set $\mathcal{N}(\g_{\bar 1})$ is clearly the set of elements $v\in \g_{\bar 1}$ annihilated by all the $G_{\bar 0}$-invariant homogeneous polynomials of positive degree on $\g_{\bar 1}$. This makes $\mathcal{N}(\g_{\bar 1})$ Zariski-closed and a cone, called the {\it odd nilpotent cone} of $\g$. Studies of such nilpotent cones were carried out in \cite{gruson2010cones, jenkins2021nilpotent, motorin2023resolution} and more.

The following theorem, proved in \cite[Theorem 4.2.1]{entova2022jacobson}, justifies our interest in neat elements.

\begin{theorem}[Super Jacobson-Morozov Lemma, \cite{entova2022jacobson}]\label{thrm:JM}
\mbox{}

Let $G$ be a quasi-reductive supergroup with Lie {superalgebra} $\g$. 

\begin{itemize}
\item Let $x\in\g_{\bar 1}$ be $\ad$-nilpotent and let $V$ be a faithful representation of $G$, inducing a representation $\rho: \g \to \gl(V)$. Then $x\in \g_{neat}$ iff $\rho(x)\in \gl(V)_{neat}$.
    \item Let $x\in\g_{neat}$, $x\neq 0$ and let $i_x:\mathbb{G}_a^{(1|1)} \hookrightarrow G$ be the corresponding injective homomorphism. Then the inclusion $i_x$ can be extended to an injective homomorphism $\bar{i}: OSp(1|2) \hookrightarrow G$. This  extension is unique up to conjugation by an element of $G_{\bar 0}$.
\end{itemize}
\end{theorem}

Let us first describe some basic properties of the sets $\mathcal{N}^{con}$, $\mathcal{N}$ and $\g_{neat}$.

The following two statements are immediate:
\begin{lemma}
The sets $\mathcal{N}^{con}$, $\mathcal{N}$, $\g_{neat}$ are closed under the conjugation action by $G_{\bar 0}$.
\end{lemma}

\begin{lemma}\label{lem:conical_orbits_in_quotient}
Let $\g, \g'$ be quasi-reductive Lie superalgebras and let $q:\g \twoheadrightarrow \g'$ be a quotient homomorphism. Then we have:
\begin{itemize}
    \item $x\in  \mathcal{N}(\g_{\bar 1}) \, \Longrightarrow\, q(x)\in   \mathcal{N}(\g'_{\bar 1}) $,
    \item $x\in  \mathcal{N}^{con}(\g_{\bar 1}) \, \Longrightarrow \, q(x)\in   \mathcal{N}^{con}(\g'_{\bar 1}) $,
    \item $x\in  \g_{neat} \, \Longrightarrow \, q(x)\in \g'_{neat} $.
\end{itemize}
\end{lemma}

The following lemma justifies the term ``conical''.
\begin{lemma}\label{lem:conical_equiv}
   For $x\in \g_{\bar 1}$, the following conditions are equivalent:
   \begin{enumerate}
       \item  $x$ is conical in the sense of \cref{def:nilpotent_elements}.
       \item $G_{\bar 0}.x \cup \{0\}$ is a cone (that is, $\C^{\times} x\subseteq G_{\bar 0}.x$),
       \item $tx\in G_{\bar 0}.x$ for infinitely many $t\in \C^{\times}$.
   \end{enumerate}

\end{lemma}
In fact, this can be reformulated for any action of an algebraic group $G_{\bar 0}$ on a finite-dimensional complex vector space $V$; we do not use the superalgebra structure here.
\begin{proof}
Clearly, $(2) \implies (3)$. It is also easy to show that $(1)\implies (2)$: if $x$ is conical, fix $h\in \g_{\bar 0}$ such that $[h,x]=x$. Then $\exp(\ad_{th})(x)=e^t x$ for any $t\in \C$, implying that $\C^{\times} x\subseteq G_{\bar 0}.x$.

It remains to check that $(3)\implies (1)$. Let $S=G_{\bar 0}.x\subset \g_{\bar 1}$ be an orbit such that $tx\in S$ for infinitely many $t\in \C^{\times}$. Let $U:=\{t\in  \C^{\times} ~:~tx\in S\}$. The orbit $S$ is locally Zariski-closed in $\g_{\bar 1}$, so $U$ is locally Zariski-closed in $\C^{\times}$ (being the preimage of $S$ under the map $\phi: \C^{\times} \to \g_{\bar 1}$, $t\mapsto tx$). Thus $U\subset \C^{\times}$ is a locally closed infinite set, implying that it is a non-empty Zariski-open subset of $\C^{\times}$.

If we now consider the map $\phi:U\to S$, $t\mapsto tx$, we have, at every $t\in U$: $\frac{d {\phi}}{d t}=x$, so $x\in T_{(tx)}S$.
Yet 
$$T_{(tx)}S=[\g_{\bar 0}, tx] = [\g_{\bar 0}, x]$$
so $x\in [\g_{\bar 0}, x]$. Hence $x\in \mathcal{N}^{con}(\g_{\bar 1})$.
  
\end{proof}

\begin{remark}\label{rmk:conical}
The set $\mathcal{N}(\g_{\bar 1})\subset \g_{\bar 1}$ is the null-cone of the linear action of the reductive algebraic group $G_{\bar 0}$ on the vector space $\g_{\bar 1}$. The set $\mathcal{N}(\g_{\bar 1})$ is naturally a cone: that is, if $x\in \mathcal{N} $ then $tx\in \mathcal{N} $ for any $t\in \C$.

The set $\mathcal{N}^{con}(\g_{\bar 1})$ is clearly conical as well, but it possesses a stronger property: for every $x\in \mathcal{N}^{con}$, the set $G_{\bar 0}.x \cup \{0\}$ is a cone. 

In contrast, the sets $G_{\bar 0}.x \cup \{0\}$ for $x\in \mathcal{N}(\g_{\bar 1})$ might not be cones themselves, as will be shown in \cref{ex:nilp_vs_conical}.
\end{remark}

We now describe the connection between the different notions above:

\begin{proposition}\label{prop:nilp_inclusions}
   We have the following inclusions:
    $$\g_{neat} \subseteq \mathcal{N}^{con}(\g_{\bar 1}) \subseteq \mathcal{N}(\g_{\bar 1}) \subseteq \mathcal{N}^{\ad}(\g_{\bar 1})\subseteq \g_{\bar 1}.$$
\end{proposition}
\begin{proof}

The inclusion $\g_{neat}\subseteq \mathcal{N}^{con}$ follows from \cref{thrm:JM} by considering the Cartan element $-h$ of $\osp(1|2)$.

If $ x\in \mathcal{N}^{con}(\g_{\bar 1})$, let $h\in \g_{\bar 0}$ such that $[h,x]=x$. Then
$$\forall t\in \C, \; \operatorname{Ad}_{exp(th)}(x) = exp(t) x \, \in \, G_{\bar 0}.x $$
and thus 
$\C^{\times}x := \{tx | t\in \C^{\times} \} \subseteq G_{\bar 0}.x$. In particular, this implies: $0\in \overline{G_{\bar 0}.x}$.

Now, assume $x\in \mathcal{N}(\g_{\bar 1})$. Then $0$ lies in the closure of the orbit of $[x,x]\in \g_{\bar 0}$. The Lie algebra $\g_{\bar 0}$ is reductive, so $[x,x]$ is nilpotent and thus $x\in \mathcal{N}^{\ad}(\g_{\bar 1})$.

\end{proof}

In \cref{cor:when_ad_nilpotent_is_conical}, we will see that in many cases, the inclusions $$\mathcal{N}^{con}(\g_{\bar 1}) \subseteq \mathcal{N}(\g_{\bar 1}) \subseteq \mathcal{N}^{\ad}(\g_{\bar 1})$$ are equalities. Yet the next two examples show that this is not necessarily the case.
\begin{example}\label{ex:sl_ad_nilpotent_not_nilpotent}
    Let $\g=\mathfrak{sl}(n|n)$ for some $n\geq 1$. Let $B\in \mathrm{Mat}_{n\times n}(\C)$ with $\det(B)\neq 0$, and let $$x=\begin{bNiceArray}{c|c}
        0& B \\
        \hline
        0 & 0
    \end{bNiceArray}. $$
This is an $\ad$-nilpotent element in $\mathfrak{sl}(n|n)_{\bar 1}$, since $[x,x]=0$.

    Given an element $H:=\begin{bNiceArray}{c|c}
        A& 0 \\
        \hline
        0 & A'
    \end{bNiceArray} \in SL(n|n)_{\bar 0}$, we have: ${\det(A)=\det(A')}$ and 
    $$ \operatorname{Ad}_H(x) = \begin{bNiceArray}{c|c}
        0& ABA'^{-1} \\
        \hline
        0 & 0
    \end{bNiceArray}$$
    Then $${\det(ABA'^{-1}) = \det(A)\det(B)\det(A')^{-1}}=\det(B)$$
    so 
    $$G_{\bar 0}.x= \left\{\begin{bNiceArray}{c|c}
        0& B' \\
        \hline
        0 & 0
    \end{bNiceArray} \,\mid \, \det(B')=\det(B)\right\}$$
    and thus the orbit $G_{\bar 0}.x$ is closed in $\g_{\bar 1}$. In particular, $0\notin \overline{G_{\bar 0}.x}$. We conclude that in this case, $\mathcal{N}(\g_{\bar 1})\neq \mathcal{N}^{\ad}(\g_{\bar 1})$.
\end{example}

\begin{example}\label{ex:nilp_vs_conical}
Consider the multiplicative algebraic group $\mathbb{G}_m$ and its Lie algebra $\g_m:= \Lie(\mathbb{G}_m)$. Let $V=\C^2$ denote the representation of $\mathbb{G}_m$ given by 
$$ \rho_V: \mathbb{G}_m \, \longrightarrow \, GL(V), \;\; t\, \longmapsto \, \begin{bmatrix}
  t &0\\
  0 &t^2
\end{bmatrix}.$$ 
Then any $\mathbb{G}_m$-orbit of $V $ has $0$ in its closure (so the nilcone of this representation is the entire space $V$), yet the only orbits which are cones are the orbits of $(0,0), (0,1), (1,0)$.

Consider the Lie superalgebra $\g:=\g_m \oplus \Pi V$ where $[a,b]=0$ whenever $a,b$ have the same parity, and $$[a,b]:=-[b, a]:=\rho_V(a)b$$ when $a \in \g_m, b\in \Pi V$ and $\rho_V$ denotes the corresponding representation of $\g_m $.

Let $G$ be the algebraic supergroup corresponding to the Harish-Chandra pair $(\mathbb{G}_m, \g )$. In this setting, $\mathcal{N}(\g_{\bar 1})=\Pi V$ while $\mathcal{N}^{con}(\g_{\bar 1}) = \{(\alpha, 0), (0, \alpha) | \alpha \in \C \}$ is the union of the coordinate axes.
\end{example}

\begin{remark}
A similar construction can be carried out for any reductive algebraic group $G_{\bar 0}$ and its representation $V$. The study of odd nilpotent orbits in $\g=\Lie(G_{\bar 0}) \oplus \Pi V$, equipped with a trivial bracket on $\Pi V$, is then just the study of the null-cone of $G_{\bar 0}$ in $V$.
\end{remark}

\subsection{Nilpotency and attractors}\label{sec:attractor}
Let $G$ be {a} quasi-reductive supergroup and $\g=\Lie(G)$.
\begin{lemma}\label{lem:attr_and_nilp_type}

Let $x\in{\mathcal{N}^{\ad}(\g_{\bar 1})}$ and $x_0\in{\g_{\bar 1}}$ an attractor of $x$.
\begin{enumerate}
    \item  $x_0\in\mathcal N^{con}(\g_{\bar 1}) \; \Longleftrightarrow \; x\in \mathcal N^{con}(\g_{\bar 1})$.
    \item $x_0\in\mathcal N(\g_{\bar 1}) \; \Longleftrightarrow \; x\in \mathcal N(\g_{\bar 1})$.
    \item $x_0=0 \; \Longleftrightarrow \; x\in \g_{neat}$.
\end{enumerate}

\end{lemma}
\begin{proof} 

\mbox{}

\begin{enumerate}
    \item  We use the attractor map $$att: \mathcal{N}^{\ad}(\g_{\bar 1})\;\longrightarrow \; \g^{\mathbf{sc}}/G_{\bar  0}.$$ 
 If $x\in \mathcal N^{con}(\g_{\bar 1})$ then $x$ and $tx$ lie on
the same $G_{\bar 0}$-orbit. By the definition of attractor, $x_0$ and $tx_0$ are then in the same $G_{\bar 0}$-orbit. Thus, $x_0$ is conical by \cref{lem:conical_equiv}. 

Now assume that $x_0\in \mathcal N^{con}(\g_{\bar 1})$. 
Note that $$att(G_{\bar 0}. (tx))=G_{\bar 0}.(tx_0)=G_{\bar 0}.x_0$$
for any $t\neq 0$. So both orbits $G_{\bar 0}.(tx), G_{\bar 0}.x$ lie in the same fiber of the map $att$. By \cref{thrm:fin_fib}, this fiber is finite, so there exists $t_0\in \C^{\times}$ and an infinite set ${U\subset\C^{\times}}$ such that
$(tx)\in G_{\bar 0}.(t_0x)$ for $t\in U$. Now \cref{lem:conical_equiv} implies that
$t_0x\in \mathcal N^{con}(\g_{\bar 1})$ and thus $x\in \mathcal N^{con}(\g_{\bar 1})$. 
\item By \cite[Lemma 4.1.3]{ES2026balanced}, $x_0\in\overline{G_{\bar 0}.x}$, so $\overline{G_{\bar 0}.x_0}\subseteq \overline{G_{\bar 0}.x}$. 

If $x_0\in\mathcal N(\g_{\bar 1})$ then $0\in \overline{G_{\bar 0}.x_0}\subseteq \overline{G_{\bar 0}.x}$ and thus $  x\in \mathcal N(\g_{\bar 1})$. 

Vice versa, assume $x\in \mathcal N(\g_{\bar 1})$. 
The closure $\overline{G_{\bar 0}.x_0} $ contains a closed $G_{\bar 0}$-orbit $S$, so $S\subseteq \overline{G_{\bar 0}.x_0}\subseteq \overline{G_{\bar 0}.x}$. 
Yet $G_{\bar 0}$ is reductive, so $\overline{G_{\bar 0}.x}$ contains just one closed orbit, and this orbit is $\{0\}$ by assumption. 
Hence $S=\{0\}$ and $x_0\in \mathcal N(\g_{\bar 1})$.
\item This is proved in \cite[Proposition B]{ES2026balanced}. 
\end{enumerate}

\end{proof}

Since a {non-zero} self-commuting odd element cannot sit inside a sub-superalgebra isomorphic to $\osp(1|2)$, we have: a self-commuting odd element is neat if and only if it is zero.

In particular, one can verify that $\g_{neat} \subsetneq \mathcal{N}^{con}$ for all simple quasi-reductive Lie superalgebras of positive defect (that is, $\g$ contains non-zero self-commuting odd elements). To see this, one must check that in all these cases there exist non-zero self-commuting conical odd elements. This follows from \cref{cor:when_ad_nilpotent_is_conical}, \cref{lem:q_n}, \cref{lem:D_2_1_a} for all types except $\p\sl(n|n)$ and $\mathfrak{spe}(n)$. For $\p\sl(n|n)$ {and $\mathfrak{spe}(n)$}, the corresponding statement follows from the description of conical orbits in \cref{sec:sl_nil_cone}, \cref{ssec:spe}. 

\subsection{Determining conical orbits}
In this subsection we establish that in many quasi-reductive Lie superalgebras, all $\ad$-nilpotent elements are in fact conical. We first prove a general lemma. Part of this lemma was proved by Jenkins and Nakano in \cite[Theorem 4.2.1]{jenkins2021nilpotent}; we will include their argument for the sake of completeness.

\begin{lemma}\label{lem:suff_cond_conical_orbit_subalgebra}
Let $G, S$ be quasi-reductive algebraic supergroups and let $\g:= \Lie(G)$, $\mathfrak{s}:=\Lie(S)$.

Assume we have an embedding $G\subseteq S$ and that the $\g$-submodule $\g\subseteq \mathfrak{s}$ splits off; in other words, assume that there exists a $\Z/2\Z$-graded subspace $\mathfrak{m} \subset \mathfrak{s}$ such that
    $$ \mathfrak{s} = \g \oplus \mathfrak{m}, \;\; [\g, \mathfrak{m}]\subset \mathfrak{m}.$$

    Then 
    \begin{enumerate}
      
        \item (cf. \cite[Theorem 4.2.1]{jenkins2021nilpotent}) Let $x\in \g_{\bar 1}$ and let $S_{\bar 0}.x$ denote the $S_{\bar 0}$ orbit of $x\in \mathfrak{s}$. Then $ S_{\bar 0}.x \cap \g$ is a finite union of ${G_{\bar 0}}$-orbits, and each such orbit is both open and closed in $ S_{\bar 0}.x \cap \g$. 
  
          \item $ \mathcal{N}^{con}(\g_{\bar 1})=\g_{\bar 1}\cap \mathcal{N}^{con}(\mathfrak{s})$.
       
    \end{enumerate}
\end{lemma}

\begin{proof}
   \begin{enumerate}

     \item
Let $x\in \g_{\bar 1}$.
We show that $S_{\bar 0}.x\cap \g$ is a finite union of $G_{\bar 0}$-orbits, following the proof in \cite{jenkins2021nilpotent}. 
Let $y\in S_{\bar 0}.x\cap \g$. We have:
$$[\mathfrak{s}_{\bar 0}, y] = [\g_{\bar 0}, y] \oplus [\mathfrak{m}_{\bar 0}, y]$$ with $[\g_{\bar 0}, y] \subseteq \g$, $ [\mathfrak{m}_{\bar 0}, y] \subseteq \mathfrak{m}$. Hence $ [\mathfrak{s}_{\bar 0}, y] \cap \g = [\g_{\bar 0}, y]$ and so $$ T_y(S_{\bar 0}.y) \cap T_y(\g_{\bar 1}) = T_y(G_{\bar 0}.y).$$

We now use \cite[Section 2.4]{jantzen2004nilpotent} or \cite[Lemma 1.10]{popov1994invariant}, which states that the above condition is sufficient to see that $S_{\bar 0}.x\cap \g$ has finitely many $G_{\bar 0}$-orbits and each such orbit is both open and closed in $ S_{\bar 0}.x \cap \g$.

        \item
It is clear that we have an inclusion $ \mathcal{N}^{con}(\g_{\bar 1})\subseteq\g_{\bar 1}\cap \mathcal{N}^{con}(\mathfrak{s})$.

Let $x\in \g_{\bar 1}\cap \mathcal{N}^{con}(\mathfrak{s})$. Let $h\in \mathfrak{s}_{\bar 0}$ be such that $[h,x]=x$. We may write $h=h_{\g}+h_{\mathfrak{m}}$ where $h_{\g}\in \g$, $h_{\mathfrak{m}}\in \mathfrak{m}$. Then $$ x=[h,x]=[h_{\g}, x]+[h_{\mathfrak{m}}, x] $$
where $ [h_{\g}, x]\in \g$, $[h_{\mathfrak{m}}, x]\in \mathfrak{m}$. But $x\in \g$, so $[h_{\mathfrak{m}}, x]=0$, $ [h_{\g}, x]=x$. Thus $x\in \mathcal{N}^{con}(\g_{\bar 1})$.

     \end{enumerate}

\end{proof}

 \begin{example} \label{ex-JN} Here are two important examples of $G\subseteq S$ satisfying the conditions of Lemma \ref{lem:suff_cond_conical_orbit_subalgebra}.
 \begin{enumerate}
 \item $\tau$ is an automorphism of $S$ of finite order and $G$ is the identity component of the supergroup of fixed points of $\tau$. 
 \item $h\in \s_{\bar 0}$ is a semisimple element and $G$ is the stabilizer of $h$ in the adjoint representation.
 \end{enumerate}
 \end{example}

\begin{remark} In the setting of \cref{lem:suff_cond_conical_orbit_subalgebra}, let $X$ be an orbit in $\mathfrak{s}$, and let $Z$ be an irreducible component of $X\cap \g$. Let $ G^0_{\bar 0}$ be the connected component of the unit in $G_{\bar 0}$. We claim that $Z$ is a single $G^0_{\bar 0}$-orbit.

Indeed, $Z$ is a $G^0_{\bar 0}$-invariant set, so it is the disjoint union of the $G^0_{\bar 0}$-orbits inside it. For any $x\in Z$, we have:
$$\dim Z {\leq} \dim  {[\mathfrak{s}_{\bar 0}, x]} \cap \g =\dim {[\g_{\bar 0}, x]} = \dim G^0_{\bar 0}.x $$
Hence $G^0_{\bar 0}.x $ is open in $Z$, and the irreducibility of $Z$ now implies that $Z=G^0_{\bar 0}.x $.

On the other hand, the irreducible components of $X\cap \g$ do not have to be equidimensional, as can be seen even in the classical example below. 

Let $S=GL(2m)$ and $G=GL(m)\times GL(m)\subset S$, with $m\geq 4$. 

Let $x\in \Lie(G)$ be the element given by the pair $(J_2, J_2) \in \gl(m)\times \gl(m)$, where $J_2$ is a Jordan block of size $2$, and let $y\in \Lie(G)$ be the element given by the pair $({J_2\oplus J_2}, 0) \in \gl(m)\times \gl(m)$. Then $S_{\bar 0}.x=S_{\bar 0}.y$ but $$\dim G_{\bar 0}.x =2m^2-2(m-1)^2-2\neq m^2-(m-2)^2-4=\dim G_{\bar 0}.y.$$

\end{remark}

The setting of \cref{lem:suff_cond_conical_orbit_subalgebra} often occurs when $\mathfrak{s}=\gl(V)$ for some representation $V$ of $\g$. In that case, we can strengthen the above statement:

\begin{proposition}\label{prop:suff_cond_conical_orbit}
Let $G$ be a quasi-reductive algebraic supergroup and let $\g:= \Lie(G)$.

 Let $V$ be a faithful representation of $\g$. Assume that the $\g$-submodule $\g\subset \gl(V)$ splits off; in other words, assume that there exists a $\Z/2\Z$-graded subspace $\mathfrak{m} \subset \gl(V)$ such that
    $$ \gl(V) = \g \oplus \mathfrak{m}, \;\; [\g, \mathfrak{m}]\subset \mathfrak{m}.$$

    Then 
    \begin{enumerate}
        \item Any $\ad$-nilpotent element $x\in \g_{\bar 1}$ is conical (in particular, nilpotent).
        \item (Due to Jenkins and Nakano, \cite{jenkins2021nilpotent}) Let $x\in \mathcal{N}^{\ad}(\g_{\bar 1})$ and let $GL(V)_{\bar 0}.x$ denote the $GL(V)_{\bar 0}$ orbit of $x$. Then $ GL(V)_{\bar 0}.x \cap \g$ is a finite union of $G_{\bar 0}$-{orbits}, each both open and closed in $ GL(V)_{\bar 0}.x \cap \g$.
        \item $\mathcal{N}^{\ad}(\g_{\bar 1}) $ has finitely many $G_{\bar 0}$-orbits. 
        
    \end{enumerate}
\end{proposition}

\begin{proof}
\mbox{}

\begin{enumerate}

    \item 
Let $x\in \mathcal{N}^{\ad}(\g_{\bar 1})$. We may assume $x\neq 0$, otherwise the statement is trivial.

Now, $x$ acts as a nilpotent operator on $V$; this induces a $\mathbb{G}_a^{(1|1)}$-module structure on $V$. Consider the decomposition of $V$ into a direct sum of indecomposable $\mathbb{G}_a^{(1|1)}$-submodules (``$x$-chains''). We will now define $h\in \gl(V)_{\bar 0}$ by defining its action on each of these chains. Given any such $x$-chain, we may choose a basis $e_1, \ldots, e_n$ for this chain, so that $x.e_i=e_{i+1}$ for $i<n$, $x.e_n=0$. Then we set $h.e_i:={i e_i}$.

Clearly, we will have $[h,x]=x$, so $x\in \mathcal{N}^{con}(\gl(V)_{\bar 1})$. By \cref{lem:suff_cond_conical_orbit_subalgebra}(2), we conclude that $x\in \mathcal{N}^{con}(\g_{\bar 1})$.

\item This follows from {(1) and} \cref{lem:suff_cond_conical_orbit_subalgebra}(1).

\item 

Consider the $GL(m|n)_{\bar 0}$-orbits in $\mathcal{N}^{\ad}(\gl(m|n)_{\bar 1})${, where $V\cong\C^{m|n}$}. These orbits are parameterized by checkered Young diagrams of total size $m+n$ (see \cite[Section 7.2]{ES2026balanced}), so there are clearly finitely many such orbits. By (2), we conclude that $\mathcal{N}^{\ad}(\g_{\bar 1}) $ has finitely many $G_{\bar 0}$-orbits.

\end{enumerate}

\end{proof}

A natural setting where the conditions of \cref{prop:suff_cond_conical_orbit} occur is when $V$ is a faithful representation of $\g$ and the supertrace form $str_V$ on $\gl(V)$ restricts to a non-degenerate form on $\g$. In that case, we may just take the complement $\mathfrak{m}:=\g^{\perp} \subset \gl(V)$ with respect to the form $str_V$.

In particular, if $\g$ has trivial center and a non-degenerate Killing form, then all the $\ad$-nilpotent elements of $\g_{\bar 1}$ are conical.

\begin{corollary}\label{cor:when_ad_nilpotent_is_conical}
    Let $m, n\geq 1$. 
    
    In the following Lie superalgebras $\g$, we have $\mathcal{N}^{con}(\g_{\bar 1})=\mathcal{N}(\g_{\bar 1})=\mathcal{N}^{\ad}(\g_{\bar 1})$:
    \begin{itemize}
        \item Classical Lie superalgebras $\gl(m|n)$, $\mathfrak{osp}(m|2n)$ for any $m, n\geq 1$, and $\mathfrak{sl}(m|n)$ for $m\neq n$,
        \item Exceptional Lie superalgebras $F(1,3)$, $G(1,2)$.
        \item Strange superalgebras $\mathfrak{pe}(n)$, $\mathfrak{q}(n)$, $\mathfrak{sq}(n)$ for any $n\geq 1$.
    
    \end{itemize}

\end{corollary}
\begin{proof}
The fact that all $\ad$-nilpotent orbits in $\gl(m|n)$ are conical is proved explicitly in \cref{prop:suff_cond_conical_orbit}.

 The Lie superalgebras $\osp(m|2n)\subset \gl(m|2n)$, $\mathfrak{pe}(n)\subset \gl(n|n)$, $\mathfrak{q}(n)\subset \gl(n|n)$ are defined as the fixed points of some involutions on the general linear Lie superalgebra (see Example \ref{ex-JN}), and $\gl(m|n)= \sl(m|n)\oplus\C $  for $m\neq n$. Therefore we can apply Proposition \ref{prop:suff_cond_conical_orbit}. 
 We also refer the reader to \cite[Appendix]{jenkins2021nilpotent} for the explicit description of the complement $\mathfrak{m}$ in the above embeddings.

Let us now consider the queer case. Recall that $\mathfrak{sq}(n)_{\bar 0}=\mathfrak{q}(n)_{\bar 0}\cong \gl_n$, while $\mathfrak{sq}(n)_{\bar 1}\cong \sl_n$, $\q(n)_{\bar 1}\cong \gl_n$ are adjoint representations of $\gl_n$; thus $\mathcal{N}^{\ad}(\q(n)_{\bar 1})\cap \s\q(n)_{\bar 1}=\mathcal{N}^{\ad}(\s\q(n)_{\bar 1})$. Furthermore, since $\mathfrak{sq}(n)_{\bar 0}=\mathfrak{q}(n)_{\bar 0}$, any $\ad$-nilpotent element of $\mathfrak{sq}(n)_{\bar 1}$ which was conical in $\mathfrak{q}(n)$ is conical in $\mathfrak{sq}(n)$. Since $\mathcal{N}^{con}(\q(n)_{\bar 1})=\mathcal{N}^{\ad}(\q(n)_{\bar 1})$, the same statement holds for $\mathfrak{sq}(n)$, too.

The superalgebras $\sl(m|n)$ ($m\neq n$), $F(1,3)$ and $G(1,2)$ also have trivial center and a non-degenerate Killing form, and the required statement follows.
\end{proof}

\begin{lemma}\label{lem:D_2_1_a}
     Let $\g$ be the exceptional Lie superalgebra $D(2| 1;{a})$ for ${a} \in \C^{\times}\setminus\{-1\}$. Then $\mathcal{N}^{con}(\g_{\bar 1})=\mathcal{N}^{\ad}(\g_{\bar 1})$.
\end{lemma}
\begin{proof}
    To prove $\mathcal{N}^{con}(\g_{\bar 1})=\mathcal{N}^{\ad}(\g_{\bar 1})$, we will use
    \cref{lem:attr_and_nilp_type}: it implies that it is enough to show that any self-commuting element in $\g_{\bar 1}$ is conical. The orbits in the set of self-commuting elements were described in \cite[Theorem 5.1]{gorelik2022duflo}, and there are exactly two: $\{0\}$ and the orbit generated by the odd root vector for the highest odd isotropic root. The root vector is clearly conical, and we are done. 

\end{proof}

\cref{prop:nilp_inclusions} together with \cref{cor:when_ad_nilpotent_is_conical}, \cref{lem:D_2_1_a}{, \cref{lem:q_n}, \cref{thrm:which_simples_are_supervisible}, \cref{lem:qred_examples_supervisible}} produce \cref{introthrm2}.

\subsection{The queer case of \texorpdfstring{$\mathfrak{psq}(n)$}{psq(n)}}\label{sec:queer}
In this section we will classify the conical and nilpotent elements in $\mathfrak{psq}(n)$. 

 Let $\g=\mathfrak{psq}(n)$ for $n\geq 3$. We begin with the following observation: under the isomorphism $ \sl_n\cong\g_{\bar 1}, \;  X\, \longmapsto\,\begin{bmatrix}
       0 &X\\
       X&0
   \end{bmatrix},$ we have: $$G_{\bar 0}.\begin{bmatrix}
       0 &X\\
       X&0
   \end{bmatrix}=\left\{ \begin{bmatrix}
       0 &Y\\
       Y&0
   \end{bmatrix} ~:~ Y \text{ is $GL(n)$-conjugate to } X\right\}.$$
\begin{lemma}\label{lem:q_n}
     Let $\g=\mathfrak{psq}(n)$ for $n\geq 3$. 
     \begin{enumerate}
    \item If $n\in 2\Z+1$ then $\mathcal{N}^{\ad}(\g_{\bar 1})=\mathcal{N}^{\ad}(\s\q(n)_{\bar 1}) $, and $\mathcal{N}^{con}(\g_{\bar 1})=\mathcal{N}^{\ad}(\g_{\bar 1})$.
         \item If $n\in 2\Z$ then $\mathcal{N}^{\ad}(\g_{\bar 1})$ contains infinitely many closed orbits and $$\mathcal{N}^{con}(\g_{\bar 1})=\mathcal{N}(\g_{\bar 1})=\mathcal{N}^{\ad}(\s\q(n)_{\bar 1})\neq \mathcal{N}^{\ad}(\g_{\bar 1}).$$
     \end{enumerate}

\end{lemma}
\begin{proof}
   Let $\g=\mathfrak{psq}(n)$ for $n\geq 3$. Under the identification $ \sl_n\cong\g_{\bar 1}$ we have a bijection $$ \{X\in \sl_n ~:~ X^2=cI_n+A \text{ for }c\in \C, \,A\in \sl_n  \text{ nilpotent} \}\;\xrightarrow{~\sim ~} \;\mathcal{N}^{\ad}(\g_{\bar 1}) .$$ 
Let $x=\begin{bmatrix}
       0 &X\\
       X&0
   \end{bmatrix}$ for $X$ satisfying $X^2=cI_n+A$ as above. 
   The eigenvalues of $X\in \sl_n$ must be $\pm \sqrt{c}$. Yet $\tr(X)=0$, so we must have either $c=0$ (in which case $x\in \mathcal{N}^{\ad}(\s\q(n)_{\bar 1})$) or $ n\in 2\Z$. 
   
   Assume $n\in 2\Z+1$. The above reasoning implies that $\mathcal{N}^{\ad}(\g_{\bar 1})=\mathcal{N}^{\ad}(\s\q(n)_{\bar 1})$. \cref{cor:when_ad_nilpotent_is_conical} and \cref{lem:conical_orbits_in_quotient} imply that $$\mathcal{N}^{\ad}(\g_{\bar 1})=\mathcal{N}^{\ad}(\s\q(n)_{\bar 1})=\mathcal{N}^{con}(\s\q(n)_{\bar 1})\subseteq \mathcal{N}^{con}(\g_{\bar 1}).$$
Since $\mathcal{N}^{con}(\g_{\bar 1})\subseteq \mathcal{N}^{\ad}(\g_{\bar 1})$, we conclude that $\mathcal{N}^{con}(\g_{\bar 1})= \mathcal{N}^{\ad}(\g_{\bar 1})$.

   Next, let $n\in 2\Z$. Let $x=\begin{bmatrix}
       0 &X\\
       X&0
   \end{bmatrix}\in \mathcal{N}^{\ad}(\g_{\bar 1})$. Then $$x\in \mathcal{N}(\g_{\bar 1}) \; \Longleftrightarrow \; 0\in \overline{G_{\bar 0}.x} \; \Longleftrightarrow \; 0\in \overline{GL_{n}.X} \; \Longleftrightarrow \; X \text{ is nilpotent } \; \Longleftrightarrow \; x\in \mathcal{N}^{\ad}(\s\q(n)_{\bar 1}).$$ 
   \cref{cor:when_ad_nilpotent_is_conical} and \cref{lem:conical_orbits_in_quotient} again imply that $\mathcal{N}^{con}(\g_{\bar 1})=\mathcal{N}(\g_{\bar 1})$. 
   
   Finally, we show that $\mathcal{N}^{\ad}(\g_{\bar 1})$ contains infinitely many closed orbits. Fix any $\lambda\in \C^{\times}$ and take any semisimple $X\in \sl_n$ with eigenvalues $\pm \lambda$. Then $GL_n.X$ is closed and does not contain $0$. Taking $x=\begin{bmatrix}
       0 &X\\
       X&0
   \end{bmatrix}$ we get: $G_{\bar 0}.x$ is a closed orbit in $ \mathcal{N}^{\ad}(\g_{\bar 1})$ which does not contain $0$.
\end{proof}

\subsection{The special case of \texorpdfstring{$\sl(n|n)$, $\p\sl(n|n)$}{sl(n|n), psl(n|n)} }\label{sec:sl_nil_cone}

In this section we will classify the conical and nilpotent elements in $\sl(n|n), \p\sl(n|n)$. 

We begin with the case of $\sl(n|n)$. Before we present the full classification, we will need some auxiliary notation and results.

\begin{notation}\label{notn:aux_sl_n_n}
        Let $x\in \mathcal{N}^{\ad}(\sl(n|n)_{\bar 1})$, and consider the Jordan form of the operator $x\in \End^{\bullet}(\C^{n|n})$ (as a linear operator). Let $V_1, \ldots, V_m$ be $x$-invariant sub-superspaces of $\C^{n|n}$, each corresponding to a single Jordan block of $x$. For any $l$, let $d_l=\lfloor\frac{\dim V_l}{2}\rfloor$ and $p_l\in \{\bar 0, \bar 1\}$ denote the parity of $\ker(x\vert_{V_l})$. Denote $$J\rk(x):=\sum_{l~:~ \dim V_l\in 2\Z} (-1)^{p_l} d_l. $$
        The value of ${J\rk(x)}$ clearly does not depend on the choice of the subspaces $V_1, \ldots, V_m$ and is, in fact, invariant under the action of $GL(n)\times GL(n)$ on $\sl(n|n)_{\bar 1}$. 
\end{notation}
\begin{example}
    Let $x\in  \mathcal{N}^{\ad}(\sl(n|n)_{\bar 1})$ have just one Jordan block with $p_1=\bar 0$. Then $x=\begin{bNiceArray}{c|c}
        0& I_n \\
        \hline
        J_n & 0
    \end{bNiceArray}$, where $J_n$ is the lower-triangular nilpotent Jordan block of rank $n-1$ and $J\rk(x) = n$.
\end{example}
Let $x\in \mathcal{N}^{\ad}(\sl(n|n)_{\bar 1})$, and let $x_0\in \sl(n|n)^{\mathbf{sc}}$ be an attractor of $x$ constructed as in \cref{ex:attractor_in_gl_m_n}. Then 
\begin{equation}\label{eq:J_rk_att}
    J\rk(x)=J\rk(x_0) = \sdim \Im(x_0).
\end{equation}

\begin{lemma}\label{lem:aux_sl_n_n_centralizer}
    Let $x\in  \mathcal{N}^{\ad}(\sl(n|n)_{\bar 1})$ and assume all the Jordan blocks of $x$ have even size. Then ${\mathfrak{c}_{\gl(n|n)}(x)}\subset \sl(n|n)_{\bar 0}$.
\end{lemma}
\begin{proof}
Recall the following easy fact (cf. \cite[Lemma 2.3.5]{ES2026balanced}): for any quasi-reductive Lie superalgebra $\g$ and any $a\in \g$, the centralizer ${\mathfrak{c}_{\g}(a)}$ is closed under taking the semisimple and nilpotent parts of its elements; this follows from the fact that the semisimple and nilpotent parts of $u\in {\mathfrak{c}_{\g}(a)}$ are polynomials in $u$.

   Let $a\in {\mathfrak{c}_{\gl(n|n)}(x)}$ and let $s$ be its semisimple part. Then $\str(a)=\str(s)$, and we need to prove that $\str(a)=\str(s)=0$. Consider the decomposition of $\C^{n|n}$ into ${s}$-eigenspaces: $\C^{n|n}=\bigoplus_\alpha V_\alpha$. Since $s\in {\mathfrak{c}_{\gl(n|n)}(x)}$, these eigenspaces are $x$-invariant. Let us decompose them into indecomposable $x$ sub-superspaces. Since all the Jordan blocks of $x$ have even size, all these sub-superspaces have superdimension $0$. This implies that $\sdim V_{\alpha}=0$ for any $\alpha$. Hence $$\str(s)=\sum_{\alpha} \alpha\sdim V_{\alpha}=0.$$

\end{proof}
\begin{remark}
    Let $x\in  \mathcal{N}^{\ad}(\sl(n|n)_{\bar 1})$ and assume all the Jordan blocks of $x$ have even size. The subgroup $SL(n|n)_{\bar 0}\subset GL(n|n)_{\bar 0} $ is a normal subgroup of codimension $1$, while the centralizers of $x$ in $SL(n|n)_{\bar 0}$, $GL(n|n)_{\bar 0}$ have the same dimension by \cref{lem:aux_sl_n_n_centralizer}. Thus $GL(n|n)_{\bar 0}.x$ is an infinite union of $SL(n|n)_{\bar 0}$-orbits, each of codimension $1$ in $GL(n|n)_{\bar 0}.x$.
\end{remark}
The following proposition describes conical nilpotent orbits in $\sl(n|n)_{\bar 1}$.
\begin{proposition}\label{lem:aux_sl_n_n_conical_suff}
Let $x\in  \mathcal{N}^{\ad}(\sl(n|n)_{\bar 1})$. Consider the Jordan form of the operator $x\in \End^{\bullet}(\C^{n|n})$ (as a linear operator). 
\begin{enumerate}
    \item When $x$ has at least one Jordan block of odd size, $x\in \mathcal{N}^{con}(\sl(n|n)_{\bar 1})$.
    \item When all the Jordan blocks of $x$ have even sizes, $x\in \mathcal{N}^{con}(\sl(n|n)_{\bar 1})$ if and only if $J\rk(x)=0$. 
\end{enumerate}
    
\end{proposition}

\begin{proof}
    Assume $x\in \sl(n|n)_{\bar 1}$ is $\ad$-nilpotent. Let $V_1, \ldots, V_m$ be $x$-invariant sub-superspaces of $\C^{n|n}$, each corresponding to a single Jordan block of $x$. For any $l$, let $d_l$, $p_l$ be as in \cref{notn:aux_sl_n_n}.
    Fix $l\in \{1, \ldots, m\}$, let $k:=\dim V_l-1$ and $v_0, \ldots, v_{k}$ be a homogeneous Jordan basis of $V_l$, so that $x.v_i = v_{i+1}$ for $i<k$, $x.v_{k}=0$, and $p_l=\bar{v}_
    {k}$.
    Define $h_l\in \End(V_l)$ to be the parity-preserving endomorphism given by $h_l.v_i:=i v_i$ for each $i=0, \ldots, k$.

    Then for any $\lambda\in \C$, we have $$[h_l+\lambda \id_{V_l}, x \rvert_{V_l}] = x \rvert_{V_l}, \quad \str(h_l+\lambda \id_{V_l})=\begin{cases}
        (-1)^{p_l}d_l &\text{ if } \dim V_l \in 2\Z\\
        (-1)^{p_l} ( d_l{+}\lambda ) &\text{ if } \dim V_l \in 2\Z+1
    \end{cases}$$
Thus modifying $\lambda$, one may modify the supertrace of $h_l+\lambda \id_{V_l}$ whenever $ \dim V_l \in 2\Z+1$.

    Assume first that at least one of the Jordan blocks of $x$ is of odd size: without loss of generality, we may assume that $\dim V_1 \in 2\Z +1$, so $\sdim V_1\neq 0$. Then we may take $h\in \End(\C^{n|n})$ given by $$ h=diag(h_1 - \lambda \id_{V_1}, h_2, h_3, \ldots, h_m) \; \text{ where } \; \lambda:=\frac{\sum_l\str(h_l)}{\sdim V_1} $$

Then \begin{align*}
    \str(h) &= \str\left(diag(h_1 , \ldots, h_m) \right) - \lambda \str (\id_{V_1}) =  \sum_l\str(h_l) - \lambda \sdim V_1 =0
\end{align*} and so $h\in \sl(n|n)_{\bar 0}$, as required.

Now assume that all the Jordan blocks of $x$ have even sizes. Take $h\in \End(\C^{n|n})$ given by $ h=diag(h_1, h_2, h_3, \ldots, h_m)$. Then $[h,x]=x$ and $  \str(h) = \sum_l\str(h_l)={J\rk(x)}$. For any $h'\in \sl(n|n)_{\bar 0}$ such that $[h',x]=x$, we have: $h-h'\in {\mathfrak{c}_{\gl(n|n)}(x)}$. By \cref{lem:aux_sl_n_n_centralizer},  $\str(h-h')=0$ i.e. $\str(h')=\str(h)={J\rk(x)}$. Thus $$x\in \mathcal{N}^{con}(\sl(n|n)_{\bar 1}) \; \Longleftrightarrow \; \exists~h'\in \sl(n|n)_{\bar 0} \text{ such that } [h',x]=x  \; \Longleftrightarrow \; {J\rk(x)}=0.$$

\end{proof}

The following lemma expands on the results of \cite[\S8.11]{BoeKujawaNakano2010}.
 \begin{lemma}\label{lem:closed_orbits_sl_n_n}
 
The closed orbits of $\ad$-nilpotent elements of $\sl(n|n)$ are:
\begin{itemize}
    \item $\{0\}$,
    \item Orbits parametrized by $\lambda \in \C^{\times}$ given by  $ 
\left\{\begin{bNiceArray}{c|c}
    0 &B\\
    \hline
    0 &0
\end{bNiceArray} \,| \, \det(B) =\lambda \right\}$,
\item Orbits parametrized by $\lambda \in \C^{\times}$ given by $ \left\{\begin{bNiceArray}{c|c}
    0 &0\\
    \hline
    B &0
\end{bNiceArray} \,| \, \det(B) =\lambda \right\}$.
\end{itemize} 
 \end{lemma}

\begin{proof}
 In \cref{ex:sl_ad_nilpotent_not_nilpotent}, we showed that the above orbits are closed. So we only need to show that any closed orbit is of this form.

Let $x\in \mathcal{N}^{\ad}(\sl(n|n)_{\bar 1})$ and let $x_0$ be its attractor constructed as in \cref{ex:attractor_in_gl_m_n}. Recall that $x_0\in \overline{SL(n|n)_{\bar 0}.x}$. 

Assume now that $SL(n|n)_{\bar 0}.x$ is closed. Then $x_0\in SL(n|n)_{\bar 0}.x$, so we may assume that $x=x_0$ and all the Jordan blocks of $x$ have size $1$ or $2$. 

If $x$ has a Jordan block of size $1$ then by \cref{lem:aux_sl_n_n_conical_suff} the element $x$ is conical, so $0\in \overline{SL(n|n)_{\bar 0}.x}$ and thus $x=0$.

Assume now that all the Jordan blocks of $x$ have size $2$. 
If the subspace $\ker(x) \subseteq \C^{n|n}$ is neither purely even nor purely odd, then by the table in \cref{sec:invariants}, all the generators of $\C[\sl(n|n)_{\bar 1}]^{SL(n|n)_{\bar 0}}$ are zero on $x$, so $0\in \overline{SL(n|n)_{\bar 0}.x}$. 

\end{proof}

We now describe how the above closed orbits occur in the closures of larger orbits and the classification of (geometric) nilpotent orbits in $\sl(n|n)_{\bar 1}$. In particular, we recover the description of the nilpotent cone $\mathcal{N}(\sl(n|n)_{\bar 1})$ of \cite[\S8.11]{BoeKujawaNakano2010}.
\begin{corollary}\label{cor:closures_of_sl_n_N_orbits}
    Let $x\in \sl(n|n)_{\bar 1}$ be $\ad$-nilpotent.
    
    If $x$, seen as an operator in $\End^{\bullet}(\C^{n|n})$, has at least one Jordan block of odd size then $x\in \mathcal{N}(\sl(n|n)_{\bar 1})$.
   Otherwise, assume that all the Jordan blocks of $x$ have even sizes. Then we have: 
    \begin{itemize}
        \item If $\ker(x)$ is purely even then $x\notin \mathcal{N}(\sl(n|n)_{\bar 1})$ and $\overline{G_{\bar 0}.x}$ contains an orbit 
    $ 
\left\{\begin{bNiceArray}{c|c}
    0 &B\\
    \hline
    0 &0
\end{bNiceArray} \,| \, \det(B) =\lambda \right\}$ for some $\lambda \neq 0$.
\item If $\ker(x)$ is purely odd then $x\notin \mathcal{N}(\sl(n|n)_{\bar 1})$ and $\overline{G_{\bar 0}.x}$ contains an orbit 
 $ \left\{\begin{bNiceArray}{c|c}
    0 &0\\
    \hline
    B &0
\end{bNiceArray} \,| \, \det(B) =\lambda \right\}$ for some $\lambda \neq 0$.
\item If $\ker(x)$ is neither purely odd nor purely even then $x\in \mathcal{N}(\sl(n|n)_{\bar 1})$. 
    \end{itemize}

\end{corollary}
\begin{proof}
The statement concerning $x$ having a Jordan block of odd size follows from \cref{lem:aux_sl_n_n_conical_suff} and the inclusion $\mathcal{N}^{con}(\sl(n|n)_{\bar 1})\subset \mathcal{N}(\sl(n|n)_{\bar 1})$. 

Let us now assume that all the Jordan blocks of $x$ have even sizes. Write $x=\begin{bNiceArray}{c|c}
    0 &B\\
    \hline
    C &0
\end{bNiceArray}$.

Then $$ G_{\bar 0}.x=\left\{\begin{bNiceArray}{c|c}
    0 &ABA'^{-1}\\
    \hline
    {A' CA^{-1}} &0
\end{bNiceArray} \, :\, A, A'\in {GL_{n}}(\C), \, {\det(A)=\det(A')}\right\}.$$ 

Hence $\overline{ G_{\bar 0}.x}$ can only contain elements of $\sl(n|n)_{\bar 1}$ of the form $\begin{bNiceArray}{c|c}
    0 &B'\\
    \hline
    C' &0
\end{bNiceArray}$ where $\det(B')=\det(B)$ and $\det(C)=\det(C')$. 
If $\ker(x)$ is either purely even or purely odd (that is, either $B$ or $C$ {has} full rank $n$ and is invertible), then the above arguments show that $0\notin \overline{ G_{\bar 0}.x}$ so $x\notin \mathcal{N}(\sl(n|n)_{\bar 1})$.

It remains to check the case when $\ker(x)$ is neither purely odd nor purely even (equivalently: when $\rk(B), ~\rk(C)<n$). By general invariant theory, $\overline{ G_{\bar 0}.x}$ contains a closed orbit, but the elements of this orbit may only be of the form $\begin{bNiceArray}{c|c}
    0 &B'\\
    \hline
    C' &0
\end{bNiceArray}$ with $\det(B')=\det(C')=0$, since $\det(B)=\det(C)=0$. By \cref{lem:closed_orbits_sl_n_n}, this implies that  $0\in \overline{ G_{\bar 0}.x}$ so $x\in \mathcal{N}(\sl(n|n)_{\bar 1})$.

\end{proof}

Let us now describe the conical and nilpotent elements in $\p\sl(n|n)$.

\begin{lemma}\label{lem:psl_nilp_orbits}
  We have: $\mathcal{N}^{\ad}(\sl(n|n)_{\bar 1}) \subsetneq \mathcal{N}^{\ad}(\p\sl(n|n)_{\bar 1}) $, and $\mathcal{N}^{\ad}(\p\sl(n|n)_{\bar 1})  $ contains infinitely many closed orbits. Moreover,
 $$\mathcal{N}^{con}(\sl(n|n)_{\bar 1}) =\mathcal{N}^{con}(\p\sl(n|n)_{\bar 1}) , \qquad \mathcal{N}(\sl(n|n)_{\bar 1}) = \mathcal{N}(\p\sl(n|n)_{\bar 1}).$$  

\end{lemma}
\begin{proof}
Recall that ${\p\sl(n|n)}$ is the quotient of $\sl(n|n)$ by its even center. This means that $\mathcal{N}^{\ad}(\sl(n|n)_{\bar 1}) \subsetneq \mathcal{N}^{\ad}(\p\sl(n|n)_{\bar 1}) $ and the $SL(n|n)_{\bar 0}$-orbits in the former are also $PSL(n|n)_{\bar 0}$-orbits. The statement concerning infinitely many closed orbits now follows from \cref{lem:closed_orbits_sl_n_n}.

Next, $\sl(n|n)_{\bar 1}=\p\sl(n|n)_{\bar 1}$ and the $SL(n|n)_{\bar 0}$-orbits coincide with the $PSL(n|n)_{\bar 0}$-orbits. Since the property of being nilpotent or conical is geometric (cf. \cref{lem:conical_equiv}), we conclude: orbits in $\sl(n|n)_{\bar 1} $ are nilpotent (respectively, conical)  if and only if they are nilpotent (respectively, conical) in $ \p\sl(n|n)_{\bar 1}$. This gives \begin{align*}
    \mathcal{N}^{con}(\sl(n|n)_{\bar 1}) &= \mathcal{N}^{con}(\p\sl(n|n)_{\bar 1})\cap \mathcal{N}^{\ad}(\sl(n|n)_{\bar 1}) , \\ \mathcal{N}(\sl(n|n)_{\bar 1}) &= \mathcal{N}(\p\sl(n|n)_{\bar 1})\cap \mathcal{N}^{\ad}(\sl(n|n)_{\bar 1}).
\end{align*}

It remains to check that for any $x\in \mathcal{N}^{\ad}(\p\sl(n|n)_{\bar 1})$ such that $x\notin \mathcal{N}^{\ad}(\sl(n|n)_{\bar 1})$, we have: $x\notin \mathcal{N}(\p\sl(n|n)_{\bar 1})$.

Indeed, such elements would be of the form  $ x= \begin{bNiceArray}{c|c}
    0 &B\\
    \hline
    C &0
\end{bNiceArray}$ where $BC= \lambda I_n +N$ for some $\lambda\neq 0$ and a nilpotent $N\in \gl_n$. Yet in that case, $\det(B)\neq 0$ and just as in \cref{ex:sl_ad_nilpotent_not_nilpotent}, the orbit $PSL(n|n)_{\bar 0}.x$ will not contain $0$ in its closure. This proves the required statement.
\end{proof}

\begin{example} 
The odd nilpotent cone in $\mathfrak{gl}(2|2)$ has two irreducible components of dimension $6$. Both these orbits are not neat. 
On the other hand, the odd nilpotent cone in $\mathfrak{sl}(2|2)$ also has two irreducible components. They have dimension $5$ and the corresponding maximal
nilpotent orbits are neat.
\end{example}

\begin{corollary}\label{cor:sl_n_n_con_vs_geom_nilp}
      Let $\g=\sl(n|n)$ or $\mathfrak{psl}(n|n)$. We have: 
      \begin{itemize}
          \item $\mathcal{N}(\g_{\bar 1})\neq \mathcal{N}^{\ad}(\g_{\bar 1})$ for all $n\geq 1$.
          \item $\mathcal{N}^{con}(\g_{\bar 1})\neq \mathcal{N}(\g_{\bar 1})$ if and only if $n\geq 3$.
      \end{itemize}
\end{corollary}
  \begin{proof}
     We may consider only the case when $\g=\sl(n|n)$ due to \cref{lem:psl_nilp_orbits}. The first inequality follows directly from \cref{cor:closures_of_sl_n_N_orbits}.
     
     By {\cref{lem:aux_sl_n_n_conical_suff}}, \cref{cor:closures_of_sl_n_N_orbits}, $\mathcal{N}^{con}(\g_{\bar 1})\neq \mathcal{N}(\g_{\bar 1})$ if and only if there exists $x\in \mathcal{N}^{\ad}(\g_{\bar 1})$ such that the Jordan blocks of $x$ all have even sizes, $\ker(x)$ is neither purely even nor purely odd but $J\rk(x)\neq 0$. When $n\geq 3$, we may always do so by letting $x$ have one Jordan block of size $2$ with $p_1=\bar 1$, and a second Jordan block of size $2n-2$ with $p_2 = \bar 0$ (that is, $\ker(x)$ is spanned by an odd vector from the first block and an even vector from the second block).
     
     Thus $x\in \mathcal{N}(\g_{\bar 1})$ but since $n>2$, we will have $J\rk(x)=n-1-1=n-2\neq 0$, so $x\notin \mathcal{N}^{con}(\g_{\bar 1})$.
     
     Finally, if $n=1$ or $n=2$ then every $x\in \mathcal{N}^{\ad}(\g_{\bar 1})$ either has an odd Jordan block (in which case $x$ is conical), or its kernel is purely even/purely odd (in which case $x$ is not nilpotent), or $x$ has precisely two Jordan blocks of size $2$ each with $p_1=\bar 1$ and $p_2 = \bar 0$ (in which case $x$ is again conical). So for $n=1,2$, $\mathcal{N}^{con}(\g_{\bar 1})= \mathcal{N}(\g_{\bar 1})$ as required.
  \end{proof}

\begin{remark}
    The set $\g_{neat}$ for $\g=\sl(n|n)$ or $\psl(n|n)$ is given by 
    $$\{x\in \mathcal{N}^{\ad}(\gl(n|n)_{\bar 1}) ~:~ \text{ all Jordan blocks of $x\in \End^{\bullet}(\C^{n|n})$ have odd sizes}\}. $$
    This follows from \cref{lem:attr_and_nilp_type}(3) together with \cref{ex:attractor_in_gl_m_n}.
\end{remark}
\subsection{The perplexing case of \texorpdfstring{$\mathfrak{spe}(n)$}{spe(n)}}\label{ssec:spe} 

Let us now consider the special periplectic supergroup $SPe(n)$ and its Lie superalgebra $\mathfrak{spe}(n)$. 

First, we explain what the $SPe(n)_{\bar 0}$-orbits in $\mathfrak{spe}(n)_{\bar 1}$ {look} like. 

Let $B, C\in \mathrm{Mat}_{n\times n}(\C)$ such that $B^t=B, C^t=-C$, and $x=\begin{bNiceArray}{c|c}
        0& B \\
        \hline
        C & 0
    \end{bNiceArray} \in \mathfrak{spe}(n)_{\bar 1}.$

    Then the $SPe(n)_{\bar 0}$-orbit of $x$ is
 \begin{equation}\label{eq:spe_orbits}
\left\{ \begin{bNiceArray}{c|c}
        0& ABA^t \\
        \hline
        {(A^t)^{-1}CA^{-1}} & 0
    \end{bNiceArray}~:~ A\in SL_n\right\}.     
 \end{equation} 
The $\ad$-nilpotent elements in $\mathfrak{spe}(n)_{\bar 1}=\mathfrak{pe}(n)_{\bar 1}$ were studied in \cite[Section 7.4]{ES2026balanced}. In particular, we proved the following statement (see \cite[Section 7.4.1]{ES2026balanced}):
\begin{lemma}\label{lem:sp_even_sized_Jordan_blocks_descr}
   Consider the matrix representation $V=\C^{n|n}$ of $\mathfrak{spe}(n)$ with the standard odd bilinear form $V\otimes V \to \Pi \triv$. 
   
   Let $x\in \mathcal{N}^{{\ad}}(\mathfrak{spe}(n)_{\bar 1})$ and assume that $x\rvert_{V}$ has Jordan blocks of even dimensions only. 
    Then we may choose an orthogonal decomposition $$V=\bigoplus_l U_l\oplus\bigoplus_j W_j$$ such that 
    \begin{itemize}
    \item the subspaces $U_l$ are indecomposable $\C[x]$-invariant sub-superspaces (Jordan blocks), and each $U_l$ is generated as a $\C[x]$-module by a vector of parity $\frac{\dim U_l}{2} $,
    \item for each $j$, we have: $W_j=W_j'\oplus W''_j$ where $W_j', W''_j$ are indecomposable $\C[x]$-invariant sub-superspaces (Jordan blocks) and $W'_j\cong\Pi (W''_j)^*$, both generated as $\C[x]$-modules by vectors of the same parity.
    \end{itemize}
\end{lemma}

We will now describe the conical and nilpotent elements in $\mathfrak{spe}(n)$. In order to do so, we will consider the embedding $\mathfrak{spe}(n)\subset\sl(n|n)$.

\begin{lemma}\label{lem:sp_nilp_orbits}
We have: $  \mathcal{N}^{\ad}(\mathfrak{spe}(n)_{\bar 1}) = \mathcal{N}^{\ad}(\sl(n|n)_{\bar 1}) \cap \mathfrak{spe}(n)$ and  $$  \mathcal{N}^{con}(\mathfrak{spe}(n)_{\bar 1}) = \mathcal{N}^{con}(\sl(n|n)_{\bar 1}) \cap \mathfrak{spe}(n) , \qquad \mathcal{N}(\mathfrak{spe}(n)_{\bar 1}) = \mathcal{N}(\sl(n|n)_{\bar 1}) \cap \mathfrak{spe}(n) .$$
Moreover, $\mathcal{N}{^{\ad}}(\mathfrak{spe}(n)_{\bar 1}) $ contains infinitely many {closed} $SPe(n)_{\bar 0}$-orbits.
\end{lemma}
\begin{proof}
The equality $  \mathcal{N}^{\ad}(\mathfrak{spe}(n)_{\bar 1}) = \mathcal{N}^{\ad}(\sl(n|n)_{\bar 1}) \cap \mathfrak{spe}(n)$ is immediate from $\mathfrak{spe}(n)\subset\sl(n|n)$.

The inclusion $\mathfrak{spe}(n)\subset\sl(n|n)$ is given by the fixed points of an involution on $\sl(n|n)$. By \cref{ex-JN}, this inclusion satisfies the conditions of \cref{lem:suff_cond_conical_orbit_subalgebra}. The explicit complement in this case is $$\mathfrak{m}:=\left\{\begin{bNiceArray}{c|c}
    A &B \\
    \hline
    C & A^t
\end{bNiceArray} \, : \, A, B, C\in \mathrm{Mat}_{n\times n}(\C), \, B^t=-B, \,C^t=C\right\}$$ (cf. \cite[Appendix]{jenkins2021nilpotent}). Thus \cref{lem:suff_cond_conical_orbit_subalgebra}(2) implies that $$  \mathcal{N}^{con}(\mathfrak{spe}(n)_{\bar 1}) = \mathcal{N}^{con}(\sl(n|n)_{\bar 1}) \cap \mathfrak{spe}(n). $$

By Proposition \ref{prop-inv} (2) below,
$ \mathcal{N}(\mathfrak{spe}(n)_{\bar 1}) =\mathcal{N}(\sl(n|n)_{\bar 1}) \cap \mathfrak{spe}(n). $

 Finally, for any $\lambda\in \C^{\times}$ consider the $SPe(n)_{\bar 0}$-orbit of $ 
\begin{bNiceArray}{cc}
    0 & \lambda I_n\\
    0 &0
\end{bNiceArray} $; this is $$ \left\{\begin{bNiceArray}{cc}
    0 &  B\\
    0 &0
\end{bNiceArray}~:~ B^t=B, ~\det(B)={\lambda^n}\right\}$$ so it is closed. Thus $\mathcal{N}{^{\ad}}(\mathfrak{spe}(n)_{\bar 1}) $ contains infinitely many {closed} $SPe(n)_{\bar 0}$-orbits.

\end{proof}

\begin{corollary}\label{cor:spe_con_vs_geom_nilp}
       Let $\g=\mathfrak{spe}(n)$. 
       
       For $n=1,2,4$, we have:
       $\mathcal{N}^{con}(\g_{\bar 1})=\mathcal{N}(\g_{\bar 1})\neq \mathcal{N}^{\ad}(\g_{\bar 1})$.
       
       For $n=3$ and $n\geq 5$, we have: $\mathcal{N}^{con}(\g_{\bar 1})\neq \mathcal{N}(\g_{\bar 1})\neq \mathcal{N}^{\ad}(\g_{\bar 1})$.
\end{corollary}

\begin{proof}
The closed $SPe(n)_{\bar 0}$-orbits in $\mathcal{N}{^{\ad}}(\mathfrak{spe}(n)_{\bar 1}) $ exhibited in \cref{lem:sp_nilp_orbits} prove that $\mathcal{N}(\g_{\bar 1})\neq \mathcal{N}^{\ad}(\g_{\bar 1})$ for $n\geq 1$.

Let us show that for $n=3$ and $n\geq 5$, we have: $\mathcal{N}^{con}(\g_{\bar 1})\neq \mathcal{N}(\g_{\bar 1}) \neq \mathcal{N}^{\ad}(\g_{\bar 1})$. 
Indeed, consider the standard odd bilinear form on $\C^{n|n}$ and the standard homogeneous basis $(e_1, \ldots, e_n, e'_1, \ldots, e'_n)$ of $\C^{n|n}$ with $\bar{e_i}=\bar 0, \bar{e'_i}=\bar 1$ for any $i$. 
The sets $\{e_1, \ldots, e_n\}$, $\{ e'_1,\ldots,e'_n \}$ are isotropic with respect to this form, while $(e_i,e'_j)=(e'_j,e_i)=0$ for $i\neq j$, $(e_i, e'_i)=(e'_i, e_i)=1$.

Take $x\in \End^{\bullet}(\C^{n|n})_{\bar 1}$ given by Jordan blocks $e_1\mapsto e'_2 \mapsto e_2\mapsto -e'_1$ and $e'_i\mapsto e_i$ for $i\geq 3$. By \cref{cor:closures_of_sl_n_N_orbits}, we have: $x\in \mathcal{N}(\sl(n|n)_{\bar 1})$. Moreover 
$$x=\begin{bNiceArray}{cc}
    0 & B\\
    C &0
\end{bNiceArray} $$
where $B=\sum_{i\geq 2} E_{ii}$ and $C=E_{21}-E_{12}$ (here we use the notation $E_{ij}\in \mathrm{Mat}_{n\times n}(\C)$ for matrix units). So  $x\in \mathfrak{spe}(n)_{\bar 1}$. Now \cref{lem:sp_nilp_orbits} implies that $x\in \mathcal{N}(\mathfrak{spe}(n)_{\bar 1})$. Yet $J\rk(x)=-2+(n-2)=n-4\neq 0$, so $x\notin \mathcal{N}^{con}(\sl(n|n)_{\bar 1})$ and thus $x\notin \mathcal{N}^{con}(\mathfrak{spe}(n)_{\bar 1})$ by \cref{lem:sp_nilp_orbits}.

It remains to check that $\mathcal{N}^{con}(\g_{\bar 1})=\mathcal{N}(\g_{\bar 1})$ for $n=1,2,4$. For $n=1,2$ this follows from \cref{cor:sl_n_n_con_vs_geom_nilp}, so we will assume $n=4$.

Let $x\in  \mathcal{N}(\mathfrak{spe}(4)_{\bar 1})$. We need to show that $x\in \mathcal{N}^{con}(\sl(4|4)_{\bar 1})$, which will imply $x\in \mathcal{N}^{con}(\mathfrak{spe}(4)_{\bar 1})$ by \cref{lem:sp_nilp_orbits}. Consider the Jordan blocks of $x$ as an operator on $\C^{4|4}$. If at least one of them is of odd size, then by \cref{lem:aux_sl_n_n_conical_suff} we have $x\in \mathcal{N}^{con}(\sl(4|4)_{\bar 1})$ and we are done. 

So we may assume that all the Jordan blocks have even sizes. The kernel $\ker(x)$ must be neither purely even nor purely odd since $x\in  \mathcal{N}(\mathfrak{spe}(4)_{\bar 1})\subset  \mathcal{N}(\sl(4|4)_{\bar 1})$. Then by \cref{lem:sp_even_sized_Jordan_blocks_descr} $x$ has at most one Jordan block of size greater than or equal to $4$. 

If such a block exists, then $x$ must have
\begin{itemize}
\item a Jordan block of size $4$, ``generated'' as a $\C[x]$-module by an even vector,
\item two additional Jordan blocks of sizes $2$, ``generated'' as $\C[x]$-modules by odd vectors. 
\end{itemize}

In that case, $J\rk(x)=-2+1+1=0$ so $x\in \mathcal{N}^{con}(\sl(4|4)_{\bar 1})$  and we are done.

If there is no such block, then $x$ has $4$ Jordan blocks of sizes $2$. Let $d$ be the number of blocks generated as $\C[x]$-modules by an even vector. Since $\ker(x)$ is neither purely even nor purely odd, we have $d\neq 0,4$, while \cref{lem:sp_even_sized_Jordan_blocks_descr} implies that $d$ must be even. Thus $d=2$, in which case $J\rk(x)=0$, so $x\in \mathcal{N}^{con}(\sl(4|4)_{\bar 1})$ and we are done.  
\end{proof}

\section{Supervisibility}\label{sec:supervisible}

    Let $G$ be a quasi-reductive supergroup, and $\g:= \Lie(G)$ its Lie superalgebra. 

\subsection{Visibility and supervisibility}

\begin{definition}\label{def:visibility}
    Let $G_{\bar 0}$ be a reductive algebraic group, and let $V$ be a complex linear representation of $G_{\bar 0}$.

    \begin{itemize}
        \item 
        We denote by $\pi_V: V\to V/G_{\bar 0}$ the map sending an element $v\in V$ to its orbit $G_{\bar 0}.v$. 
        \item We denote by $ V//G_{\bar 0}:=\mathrm{Spec}_m(\C[V]^{G_{\bar 0}})$ the variety of closed $G_{\bar 0}$-orbits in $V$, and by $cl_V: {V/G_{\bar 0}}\to V//G_{\bar 0}$ the map sending an orbit $X$ to the unique closed orbit in $\overline{X}$ (such a closed orbit is unique since $G_{\bar 0}$ is reductive). 
        We will also denote: $\overline{\pi}_V:=cl_V\circ \pi_V$.
        \item We say that $V$ is {\it visible} if $cl_V^{-1}(\{0\})$ is finite; that is, if the null-cone $\overline{\pi}_V^{-1}(\{0\})$ has finitely many $G_{\bar 0}$-orbits.
    \end{itemize}
\end{definition}
The following lemma is given as \cite[Corollary 3 to Proposition 5.1]{popov1994invariant}:
\begin{lemma}\label{lem:visible_is_fully_visible}
    Let $G_{\bar 0}$ be a reductive algebraic group, and let $V$ be a visible linear representation of $G_{\bar 0}$. Then the map $cl_V$ has finite fibers; that is, $\overline{\pi}_V^{-1}(X)$ has finitely many $G_{\bar 0}$-orbits for any $X\in  V//G_{\bar 0}$.
\end{lemma}
In other words, for any closed orbit $X$ in a visible representation $V$, only finitely many $G_{\bar 0}$-orbits contain the closed orbit $X$ in their closures. 

\begin{example}
    Let $G$ be a quasi-reductive supergroup. Then $\g_{\bar 0}:=\mathrm{Lie}(G_{\bar 0})$ is always a visible $G_{\bar 0}$-representation, while $\g_{\bar 1}$ is a visible $G_{\bar 0}$-representation if and only if $\mathcal{N}(\g_{\bar 1})$ has finitely many $G_{\bar 0}$-orbits.
\end{example}

\begin{definition}
    Let $G$ be a quasi-reductive supergroup. We will call the quasi-reductive Lie superalgebra $\g:=\mathrm{Lie}(G)$ {\it supervisible} if $\g^{\mathbf{sc}}$ has finitely many $G_{\bar 0}$-orbits.
\end{definition}

The following are easy corollaries of \cref{thrm:fin_fib}:
\begin{corollary}\label{cor:supervisible_equivalent}
     The Lie superalgebra $\g$ is supervisible if and only if the set $\mathcal{N}^{\ad}(\g_{\bar 1})/G_{\bar 0}$ is finite.
\end{corollary}

\begin{corollary}\label{cor:supervisible_is_visible}
    If $\g$ is supervisible then $\g_{\bar 1}$ is a visible $G_{\bar 0}$-representation.
\end{corollary}
\begin{proof}
    If $\g$ is supervisible then by \cref{thrm:fin_fib} we have finitely many $G_{\bar 0}$-orbits in $\mathcal{N}^{\ad}(\g_{\bar 1})$. Since $\mathcal{N}(\g_{\bar 1}) \subset \mathcal{N}^{\ad}(\g_{\bar 1})$, we conclude that $\g_{\bar 1}$ is visible.
\end{proof}

\begin{theorem}\label{thrm:supervis_fibers_of_square}
 Let $G$ be a quasi-reductive supergroup and $\g:= \Lie(G)$.
Let $\kappa:\g_{\bar 1}\to\g_{\bar 0}$ be given by $x\mapsto [x,x]$ and let $\overline{\kappa}:\g_{\bar 1}/G_{\bar 0}\to \g_{\bar 0}/G_{\bar 0} $ be the map induced by $\kappa$.

Then $\overline{\kappa}$ has finite fibers iff $\overline{\kappa}^{-1}(\{0\})$ is finite (that is, iff $\g$ is supervisible).
\end{theorem}
\begin{proof} 
Let us first describe the general set-up.
Recall that since $G_{\bar 0}$ is reductive, the ring
of invariants $R:=\C[\g_{\bar 0}]^{G_{\bar 0}}$ is generated by finitely many homogeneous invariants $\chi_1,\dots,\chi_r$. Let $S:=\C[\g_{\bar 1}]^{G_{\bar 0}}$. 

The map $\kappa:\g_{\bar 1}\to \g_{\bar 0}$ induces an algebra homomorphism $\kappa^*:R\to S$, which in turn induces the morphism of affine varieties $\tilde\kappa: \mathrm{Spec}_{m} S\to  \mathrm{Spec}_{m} R$. In terms of orbits, this map is precisely the map $\g_{\bar 1}//G_{\bar 0} \to \g_{\bar 0}//G_{\bar 0}$ given by $X\mapsto cl_{\g_{\bar 0}}(\overline{\kappa}(X))$. 

We obtain a commutative diagram
$$\xymatrix{&\g_{\bar 1} \ar[d]^{\pi_{\g_{\bar 1}}} \ar@/_2pc/[dd]_{\overline{\pi}_{\g_{\bar 1}}} \ar[r]^{\kappa} &\g_{\bar 0} \ar[d]_{\pi_{\g_{\bar 0}}}  \ar@/^2pc/[dd]^{\overline{\pi}_{\g_{\bar 0}}}  \\ &\g_{\bar 1}/G_{\bar 0} \ar[d]^{cl_{\g_{\bar 1}}} \ar[r]^{\overline{\kappa}} &\g_{\bar 0}/G_{\bar 0} \ar[d]_{cl_{\g_{\bar 0}}}\\ &\g_{\bar 1}//G_{\bar 0} \ar[r]^{\tilde \kappa} &\g_{\bar 0}//G_{\bar 0}}.$$
To prove the theorem, we have to show that if $\g$ is supervisible then
$\overline{\kappa}$ has finite fibers. Assume that $\g$ is supervisible. By \cref{cor:supervisible_is_visible},  $\g_{\bar 1}$ is a visible $G_{\bar 0}$-representation. Furthermore, the same assumption guarantees that the fiber $\tilde\kappa^{-1}(0)$ is finite.

By our assumption, the $G_{\bar 0}$-representations $\g_{\bar 1}, \g_{\bar 0}$ are visible. \cref{lem:visible_is_fully_visible} then implies that $cl_{\g_{\bar 1}}, cl_{\g_{\bar 0}}$ have finite fibers. So we may reduce the problem to the following one: under the assumption that the fiber $\tilde\kappa^{-1}(0)$ is finite, we need to prove that $\tilde{\kappa}: \g_{\bar 1}//G_{\bar 0} \to \g_{\bar 0}//G_{\bar 0}$ (equivalently, $\tilde{\kappa}: \mathrm{Spec}_{m} S\to  \mathrm{Spec}_{m} R$) has finite fibers.

We set $f_i:=\kappa^*(\chi_i)$.  

It is clear that $\mathcal{N}^{\ad}(\g_{\bar 1}) $ is the set of zeros of the ideal $I=(f_1,\dots, f_r)\subset\C[\g_{\bar 1}]$. In other words, $\mathcal{N}^{\ad}(\g_{\bar 1}) = \overline{\pi}_{\g_{\bar 1}}^{-1}(\widetilde{\kappa}^{-1}(0))$, since nilpotent elements in $\g_{\bar 0}$ have $0$ in their closure. 

Since $\g$ is supervisible, $\mathcal{N}^{{\ad}}(\g_{\bar 1})$ has finitely many $G_{\bar 0}$-orbits. Therefore it has only one closed orbit $0$ and $\tilde\kappa^{-1}(\{0\})={\{0\}}$.

Let $F_y:=\tilde\kappa^{-1}(\tilde\kappa(y))$ denote the fiber of the map $\tilde{\kappa}$ at $y$ and $\dim_y F_y$ its local dimension at $y$.
Let us prove that $F_y$ is finite for any $y\in  \mathrm{Spec}_{m} S \cong \g_{\bar 1}//G_{\bar 0}$. 
Let $$Z:=\{y\in  \mathrm{Spec}_{m} S ~|~\dim_y F_y>0\}.$$ 
By our assumption, $0\notin Z$. We will show that $Z=\emptyset$, completing the proof.

By the upper semicontinuity of the fiber's local dimension (see \cite[Theorem 14.8]{eisenbud1995commutative}), $Z$ is Zariski closed in $ \mathrm{Spec}_{m} S$.
We claim that if $Z\neq \emptyset$ then $0\in Z$, leading to a contradiction.

To prove this, consider the action of $\C^{\times}$ on $\mathrm{Spec}_{m} S \cong \g_{\bar 1}//G_{\bar 0}$ given by $\lambda.y:=G_{\bar 0}. (\lambda x)$ for $\lambda\in\C^\times$ and $y:=G_{\bar 0}. x \in \g_{\bar 1}//G_{\bar 0}$. This action sends a closed orbit to a closed orbit, and $$F_{\lambda.y} = \{\lambda.{z} ~| ~{z}\in F_y\}.$$

Now let $y:=G_{\bar 0}. x$ be a closed orbit lying in $Z$. Then for any $\lambda\in\C^\times$, the fiber
$F_{\lambda.y} $ is isomorphic to the fiber $F_{y}$, so $\lambda.y\in Z$ as well. 

This means $Z$ is invariant under the action of $\C^{\times}$. The closure of any $\C^{\times}$-orbit contains $0$, and $Z$ is {Zariski} closed, so $0\in Z$. But by our assumption $0\notin Z$ and we get a contradiction unless $Z=\emptyset$.

Since every fiber of $\tilde\kappa$ has local dimension 0 at each of its points, we conclude that every fiber of $\tilde\kappa$ is finite, completing the proof.
\end{proof}

\subsection{Supervisibility criteria}

\begin{lemma}\label{lem_Levi} Let $s$ {be} a semisimple element of $\g_{\bar 0}$. 

Then 
the natural map $\g^s_{\bar 1}/G^s_{\bar 0}\to\g_{\bar 1}/G_{\bar 0}$ has finite fibers.    
\end{lemma}
\begin{proof} Let $\g = \bigoplus_i \g^{(i)}$ be the eigenspace decomposition of $\g$ with respect to the semisimple operator $\ad_s$. 

Let $x\in\g^s_{\bar 1}$. Then $T_x (G^s_{\bar 0}\cdot x)=[\g^s_{\bar 0},x]$. Since $x\in\g^s_{\bar 1}$, we have: $ [\g^s_{\bar 0},x]\subseteq \g^s$, so $[\g^s_{\bar 0},x]\subseteq  [\g_{\bar 0},x]\cap \g^s$. Let us prove that this is an {equality}. Take $v\in [\g_{\bar 0},x]\cap \g^s$ and write $v=[u, x]$ for some $u\in \g_{\bar 0}$. Let $u=\sum u_i$ so that $u_i\in \g^{(i)}$. Then $v=\sum_i [u_i, x] $ and $[u_i, x]\in \g^{(i)}$. Yet $v\in \g^{(0)}$, so $[u_i, x]=0$ for $i\neq 0$. Thus $v\in [\g^s_{\bar 0},x]$.
Hence
$$T_x (G^s_{\bar 0}\cdot x)=[\g_{\bar 0},x]\cap \g^s=T_x (G_{\bar 0}\cdot x) \cap \g^s.$$

Therefore, $(G_{\bar 0}\cdot x) \cap \g^s$ is the union of finitely many $G_{\bar 0}^s$-orbits, as required.
\end{proof}
\begin{lemma} Let $\g$ be a supervisible superalgebra. Then 
\begin{enumerate}
    \item If $s$ is a semisimple element of $\g_{\bar 0}$ then $\g^s$ is supervisible. In particular, any Cartan 
    subalgebra of $\g$ is supervisible.
    \item Let $\h_{\bar 0}\subset \g_{\bar 0}$ be a Cartan subalgebra. Every $\h_{\bar 0}$-weight space in the $\g_{\bar 0}$-module $\g_{\bar 1}$ of nonzero weight has multiplicity $1$.
    \end{enumerate}
    \end{lemma}
\begin{proof}

\mbox{}
\begin{enumerate}
    \item Follows from \cref{lem_Levi} since ${(\g^s)^{\mathbf{sc}}/G^s_{\bar 0}\to \g^{\mathbf{sc}}/G_{\bar 0}}$ has finite fibers.
    \item Let $U_\alpha$ be the $\mathfrak{h}_{\bar 0}$-weight subspace in $\g_{\bar 1}$ of weight $\alpha\neq 0$, and $\mathfrak{g}_\beta$ be the $\mathfrak{h}_{\bar 0}$-root space of $\mathfrak{g}_{\bar 0}$ for the root $\beta$.
Then $[\g_{\beta}, U_{\alpha}]\subseteq U_{\alpha+\beta}$ and for any $x\in U_\alpha$ we have
$${T_x(G_{\bar 0}\cdot x)\cap U_\alpha}=[\g_{\bar 0},x]\cap U_\alpha=[\h_{\bar 0},x]=T_x(H\cdot x)$$
where $H$ is the maximal torus of $G_{\bar 0}$ such that $\h_{\bar 0}=\Lie(H)$. 
Thus, the map $U_\alpha/H\to \g_{\bar 1}/G_{\bar 0} $
 has finite fibers by a theorem of Richardson, see \cite[Lemma 1.10]{popov1994invariant}. 
 
 Assume $\dim U_\alpha\geq 2$. Then $U_\alpha/H$ is infinite. On the other hand, ${U_\alpha}\subset \mathcal{N}^{{\ad}}(\g_{\bar 1})$, since $[U_{\alpha}, U_{\alpha}]$ sits in the $\h_{\bar 0}$-weight subspace of $\g_{\bar 0}$ of weight $2\alpha\neq 0$. Hence $\mathcal{N}^{{\ad}}(\g_{\bar 1})$ has infinitely many orbits, contradicting the supervisibility of $\g$.
\end{enumerate}


\end{proof}
\subsection{Main result: supervisibility of simple Lie superalgebras}

\begin{lemma}\label{lem:qred_examples_supervisible}
    The Lie superalgebras $\gl(m|n)$, $\mathfrak{pe}(n)$, $\q(n)$ and $\s\q(n)$ are supervisible.
\end{lemma}
\begin{proof}
    For  $\gl(m|n)$, $\mathfrak{pe}(n)$, $\q(n)$, supervisibility follows from \cref{prop:suff_cond_conical_orbit} (3), due to the split embeddings $\mathfrak{pe}(n)\subset\gl(n|n)$, $\q(n)\subset\gl(n|n)$ as in \cref{cor:when_ad_nilpotent_is_conical}. The supervisibility of $\s\q(n)\subset \q(n)$ follows from the supervisibility of $\q(n)$ or from direct correspondence between $\s\q(n)_{\bar 1}/SQ(n)_{\bar 0}$ and $\sl_n/GL_n$. 
\end{proof}
\begin{theorem}\label{thrm:which_simples_are_supervisible}
    Let $\g$ be a simple quasi-reductive Lie superalgebra. Then the following conditions are equivalent:
    \begin{enumerate}
        \item $\g$ is supervisible,
        \item $\mathcal{N}^{\ad}(\g_{\bar 1})$ has finitely many closed orbits,
        \item $\g$ is neither $\mathfrak{psl}(n|n), \mathfrak{spe}(n)$ ($n\in \Z_{\geq 1}$) nor $\mathfrak{psq}(2n)$ for $n\in \Z_{\geq 2}$.
    \end{enumerate}
\end{theorem} 

\begin{proof}
The claim is clearly true when $\g$ is a simple Lie algebra, so we will ignore this case.

Recall that by \cref{cor:supervisible_equivalent}, $\g$ is supervisible if and only if $\mathcal{N}^{\ad}(\g_{\bar 1})$ has finitely many orbits, so $(1)\implies (2)$.

We will now show that $(3)\implies (1)$ by showing that any $\g\neq \mathfrak{psl}(n|n), \mathfrak{spe}(n), \mathfrak{psq}(2n)$ is supervisible. 

If $\g$ is a basic simple Lie superalgebra of defect $1$ (that is, ${D(2|1; a)},\; F(1,3), \;G(1,2)$, $\mathfrak{sl}(1|n)$ for $n>1$,
$\mathfrak{osp}(2|2n)$, $\mathfrak{osp}(3|2n)$, $\mathfrak{osp}(m|2)$), then $\g^{\mathbf{sc}}:=\{x\in \g_{\bar 1}:[x,x]=0\}$ has either one or two nontrivial $G_{\bar 0}$-orbits (see \cite[Section 7.6]{ES2026balanced}). 

We now check supervisibility for $\g= \sl(m|n)$ (when $m\neq n$) and $\g=\osp(m|2n)$. Here supervisibility follows from \cref{prop:suff_cond_conical_orbit} (3), due to the split embeddings $\sl(m|n)\subset \gl(m|n)$ (when $m\neq n$), $\osp(m|2n)\subset \gl(m|2n)$.

To prove the claim for $\g=\mathfrak{psq}(2n+1)$ for $n\geq 1$, recall \cref{lem:q_n}(1) and its proof: we have a bijection between the set $ \mathcal{N}^{\ad}(\g_{\bar 1})/G_{\bar 0} $ and the set of ${GL(2n+1)}$-orbits in the nilpotent cone of ${\sl_{2n+1}}$. The latter set of orbits is finite, so $ \mathcal{N}^{\ad}({\g_{\bar 1}})/G_{\bar 0} $ is finite as well.

Finally, we show that $(2)\implies (3)$.

The Lie superalgebra $\g=\mathfrak{psq}(2n)$ for $n\geq 2$ has infinitely many closed orbits in $\mathcal{N}^{\ad}(\g_{\bar 1})$ due to \cref{lem:q_n}{(2)}. 
It remains to show that $\g=\mathfrak{psl}(n|n), \mathfrak{spe}(n)$ (for $n\in \Z_{\geq 1}$) have infinitely many closed orbits in $\mathcal{N}^{\ad}(\g_{\bar 1})$.
The statement for $\mathfrak{psl}(n|n)$ is proved in \cref{lem:psl_nilp_orbits}, while the statement for $\mathfrak{spe}(n)$ is proved in \cref{lem:sp_nilp_orbits}.

\end{proof}

\section{Invariant polynomials on \texorpdfstring{$\mathfrak{g}_{\bar 1}$}{the odd part of g}}\label{sec:invariants}
\subsection{Invariant polynomials}
Let $G$ be a quasi-reductive supergroup with connected underlying reductive group $G_{\bar 0}$ and $\g=\Lie(G)$.
For simple and classical quasi-reductive supergroups $G$ listed in the Introduction (\cref{intro}), the ring
$\mathbb{C}[\mathfrak{g}_{\bar 1}]^{G_{\bar 0}}=S(\mathfrak{g}_{\bar 1}^*)^{G_{\bar 0}}
=S(\mathfrak{g}_{\bar 1}^*)^{\mathfrak{g}_{\bar 0}}$ is a polynomial ring (\cite[\S8.8]{BoeKujawaNakano2010}). Table~\ref{tab:invariants} below lists the generators of this ring and their degrees; the latter have been listed explicitly in \cite{BoeKujawaNakano2010}.


\newpage
\begin{notation}
\mbox{}

\begin{itemize}
    \item For a square matrix $Y$ we write $c_k(Y)$ for the $k$-th elementary symmetric function
of the eigenvalues of $Y$, i.e.\ $\det(t-Y)=\sum_k (-1)^k c_k(Y)\,t^{N-k}$. 
\item 
$\mathrm{Pf}$ denotes the Pfaffian of a skew-symmetric matrix.

\item \emph{Types $\mathfrak{gl}$, $\mathfrak{sl}$, $\mathfrak{psl}$, $\mathfrak{osp}(m|2n)$, $\mathfrak{pe}$, $\mathfrak{spe}$.} Write an odd element $x$ as 
$x=\begin{pmatrix}0&B\\ C&0\end{pmatrix}$.

\item \emph{Types $\mathfrak{q}$, $\mathfrak{pq}$, $\mathfrak{sq}$, $\mathfrak{psq}$.}  Write an odd element $x$ as
$x=\begin{pmatrix}0&X\\ X&0\end{pmatrix}$ with $X\in\mathfrak{gl}_n$ (for $\mathfrak{q}(n)$,
$\mathfrak{pq}(n)$) or $X\in\mathfrak{sl}_n$ (for $\mathfrak{sq}(n)$, $\mathfrak{psq}(n)$).
\item \emph{Type $D(2|1;a)$.} Here
$\g_{\bar 0} = \sl_2\times \sl_2\times \sl_2$, $\mathfrak{g}_{\bar 1}=\mathbb{C}^2\otimes\mathbb{C}^2\otimes\mathbb{C}^2$. Let $x\in \g_{\bar 1}$, write $[x,x]=(y_1,y_2, y_3)$ where $y_i\in \sl_2$. Then $\det(y_i)$ are proportional to one another and to Cayley's hyperdeterminant $\mathrm{Det}(x)$ with non-zero coefficients. 

\item \emph{Type $G(1,2)=G(3)$.} Here $\mathfrak{g}_{\bar 1}=W\otimes\mathbb{C}^2$,
where $W=\mathbb{C}^7$ with the $G_2$-invariant symmetric form $q$. We write an odd element as  $x=u\otimes e_1+v\otimes e_2$ with $u,v\in W$, and $(e_1, e_2)$ is a basis of $\C^2$.
\item \emph{Type  $F(1,3)=F(4)$.} Here $\mathfrak{g}_{\bar 1}=W\otimes\mathbb{C}^2$, where
$W=\mathbb{C}^8$ is the spin module with the $Spin(7)$-invariant symmetric form $q$. 

We write  an odd element as $x=u\otimes e_1+v\otimes e_2$ with $u,v\in W$.
\end{itemize}
\end{notation}

\begin{table}[H]
\small
\begin{tabular}{|p{2cm}|p{3.2cm}|p{6cm}|p{3.2cm}|}
\hline
$\mathfrak{g}$ & $G_{\bar 0}$ & $\mathbb{C}[\mathfrak{g}_{\bar 1}]^{G_{\bar 0}}$ & degrees of\newline generators\\
\hline\hline
simple Lie \newline
algebra & & $\mathbb{C}$ & --- \\
\hline
$\mathfrak{gl}(m|n)$; \newline $\mathfrak{sl}(m|n)$, \newline$m\neq n$
 & $GL_m\times GL_n$; \newline $S(GL_m\times GL_n)$
 & $\mathbb{C}\big[c_1(BC),\dots,c_r(BC)\big]$, \newline $r:=\min(m,n)$
 & $2,4,\dots,2r$ \\
\hline
$\mathfrak{sl}(n|n)$; \newline $\mathfrak{psl}(n|n)$, \newline$n\geq 2$
 & $S(GL_n\times GL_n)$; \newline $S(GL_n\times GL_n)/\mathbb{C}^\times$
 & $\mathbb{C}\big[c_1(BC),\dots,c_{n-1}(BC),$ \newline $\phantom{\mathbb{C}\big[}\det B,\ \det C\big]$
 & $2,4,\dots,2n-2,n, n$ \\
\hline
$\mathfrak{osp}(m|2n)$, \newline $m$ odd or \newline $m>2n$
 & $SO(m)\times Sp(2n)$
 & $\mathbb{C}\big[c_2(BC),c_4(BC),\dots,c_{2s}(BC)\big]$, \newline $s:=\min(\lfloor m/2\rfloor,n)$
 & $4,8,\dots,4s$ \\
\hline
$\mathfrak{osp}(2k|2n)$, \newline$k\leq n$
 & $SO(2k)\times Sp(2n)$
 & $\mathbb{C}\big[c_2(BC),\dots,c_{2k-2}(BC),\ \mathrm{Pf}(BC)\big]$
 & $4,\dots,4k-4,\ 2k$ \\
\hline
$D(2|1;a)$
 & $SL_2\times SL_2\times SL_2$
 & $\mathbb{C}\big[\mathrm{Det}(x)\big]$
 & $4$ \\
\hline
$G(1,2)$; \newline $F(1,3)$
 & $G_2\times SL_2$; \newline $Spin(7)\times SL_2$
 & $\mathbb{C}\big[\,q(u,u)\,q(v,v)-q(u,v)^2\,\big]$
 & $4$ \\
\hline
$\mathfrak{pe}(n)$
 & $GL_n$
 & $\mathbb{C}\big[c_2(BC),c_4(BC),$\newline $\phantom{\mathbb{C}\big[c_2(BC),c_4(BC),}\dots,c_{2\lfloor n/2\rfloor}(BC)\big]$
 & $4,8,\dots,4\lfloor n/2\rfloor$ \\
\hline
$\mathfrak{spe}(n)$,\newline $n=2l+1$
 & $SL_n$
 & $\mathbb{C}\big[c_2(BC),\dots,c_{2l}(BC),\ \det B\big]$
 & $4,\dots,4l,\ n$ \\
\hline
$\mathfrak{spe}(n)$, \newline $n=2l$
 & $SL_n$
 & $\mathbb{C}\big[c_2(BC),\dots,c_{2l-2}(BC),$ \newline $\phantom{\mathbb{C}\big[}\mathrm{Pf}(C),\ \det B\big]$
 & $4,\dots,4l-4,\ l,\ n$ \\
\hline
$\mathfrak{q}(n)$; \newline $\mathfrak{pq}(n)$
 & $GL_n$; \newline $PGL_n$
 & $\mathbb{C}\big[c_1(X),\dots,c_n(X)\big]$
 & $1,2,\dots,n$ \\
\hline
$\mathfrak{sq}(n)$; \newline $\mathfrak{psq}(n)$
 & $GL_n$; \newline $PGL_n$
 & $\mathbb{C}\big[c_2(X),\dots,c_n(X)\big]$
 & $2,3,\dots,n$ \\
\hline
\end{tabular}

\medskip
\caption{Generators of $\mathbb{C}[\mathfrak{g}_{\bar 1}]^{G_{\bar 0}}$.}
\label{tab:invariants}
\end{table}
\subsection{Corollaries of the invariants' table}
Let $G$ be a quasi-reductive supergroup with connected underlying reductive group $G_{\bar 0}$ and $\g=\Lie(G)$. Let  $\kappa:\g_{\bar 1}\to\g_{\bar 0}$ be given by $x\mapsto [x,x]$.

The following proposition follows from direct inspection of \cref{tab:invariants}.
\begin{prop}\label{prop-inv} Let $\g$ be a Lie superalgebra from the Table 1.
\begin{enumerate}
    \item Let $\g$ be supervisible and $\g\neq \q(n),\s\q(n),\p\s\q(n)$. 
    
    Then the map 
    $\kappa^*:\C[\g_{\bar 0}]^{G_{\bar 0}}\to \C[\g_{\bar 1}]^{G_{\bar 0}}$ is surjective. 
    \item Let $\g=\s\p\mathfrak{e}(n)$, $\s=\sl(n|n)$ and $\varphi:\g\to\s$ be the canonical embedding.
    Consider the restriction map $\varphi^*:\C[\s_{\bar 1}]^{S_{\bar 0}}\to \C[\g_{\bar 1}]^{G_{\bar 0}}$. Then $\C[\g_{\bar 1}]^{G_{\bar 0}}$ is integral over $\varphi^*(\C[\s_{\bar 1}]^{S_{\bar 0}}) $. In particular, $\mathcal N(\g_{\bar 1})=\mathcal N(\s_{\bar 1})\cap\g_{\bar 1}$.
\end{enumerate}
    
\end{prop}
\begin{corollary}
    Let $\g$ be supervisible and $\g\neq \q(n),\s\q(n),\p\s\q(n)$.
    Let $$\overline{\kappa}:\g_{\bar 1}/G_{\bar 0}\to \g_{\bar 0}/G_{\bar 0} , \qquad \widetilde{\kappa}:\g_{\bar 1}//G_{\bar 0}\to \g_{\bar 0}//G_{\bar 0} $$ be the maps induced by $\kappa:\g_{\bar 1}\to \g_{\bar 0}$, $x\mapsto [x,x]$. Then $ \widetilde{\kappa}$ is a closed embedding, so every fiber of $\overline{\kappa} $ contains at most one closed orbit. 
\end{corollary}
Finally, we mention the following nice description obtained using Claude Opus 5.5:
\begin{remark}\label{rmk:D_2_1_a}
    Let $\g=D(2|1;a)$ with $\g_{\bar 0} \cong \sl_2\times \sl_2\times \sl_2$, $\mathfrak{g}_{\bar 1}=\C^2\otimes \C^2\otimes \C^2$. Then 

    $$\kappa(\mathfrak{g}_{\bar 1})=\Big\{(y_1,y_2,y_3)\in \g_{\bar 0} \ :\ \tfrac{\det y_1}{(1+a)^2}=\det y_2=\tfrac{\det y_3}{a^2}\Big\}\setminus\bigcup_{\{i, j, k\}=\{1,2,3\}}\{y_i, y_j\neq 0,~y_k=0 \}.$$
\end{remark}

     \section{Closure of \texorpdfstring{$\mathcal{N}^{con}(\g_{\bar 1})$}{the set of conical elements}}\label{sec:topology}
Let $G$ be a quasi-reductive supergroup and $\g=\Lie(G)$. Recall that the set $\mathcal{N}(\g_{\bar 1})$ is Zariski closed, so $\overline{\mathcal{N}^{con}(\g_{\bar 1})}\subseteq \mathcal{N}(\g_{\bar 1})$. This inclusion may be strict (e.g. in \cref{ex:nilp_vs_conical}, the former is the union of the coordinate axes), but we have the following positive result:
\begin{proposition}
Let $\g$ be a quasi-reductive simple Lie superalgebra $\g \neq \mathfrak{spe}(n)$ ($n\neq 1,2,4$), or $\g=\gl(m|n), ~\mathfrak{pe}(n), ~\q(n),~ \s\q(n), ~\sl(n|n)$.
   
    We have: $\overline{\mathcal{N}^{con}(\g_{\bar 1})}= \mathcal{N}(\g_{\bar 1})$.
\end{proposition}
\begin{proof}
 Recall that $\mathcal{N}^{con}(\g_{\bar 1})= \mathcal{N}(\g_{\bar 1})$ for almost all of these Lie superalgebras, so we only need to prove our statement in the remaining cases: for $\sl(n|n), ~\p\sl(n|n)$ with $n\geq 3$. Moreover, the $\psl(n|n)$ case follows from the $\sl(n|n)$ case due to \cref{lem:psl_nilp_orbits}. In the $\sl(n|n)$ case, it is enough {to} show that given $x\in \mathcal{N}(\sl(n|n)_{\bar 1})$ which has two Jordan blocks of even sizes with kernels of opposite parity, $x$ is a degeneration of $y_t$ for some elements $y_t\in \mathcal{N}^{\ad}(\sl(n|n)_{\bar 1})$, where each $y_t$ has a Jordan block of odd size (so $y_t\in  \mathcal{N}^{con}(\sl(n|n)_{\bar 1})$). 

Let $V_1, V_2$ denote the ${\C[x]}$-invariant sub-superspaces of $\C^{n|n}$ corresponding to our two blocks. Let $\dim V_1=2a$, $\dim V_2=2b$, and choose Jordan bases $v_0\mapsto v_1\mapsto\ldots\mapsto v_{2a-1}\mapsto 0$ of $V_1$ and $w_0\mapsto w_1\mapsto\ldots\mapsto w_{2b-1}\mapsto 0$ of $V_2$. Then $\bar v_i= i \mod 2$ and $\bar w_j= j+1 \mod 2$; in particular, $v_{2a-1}$ is odd and $w_1$ is even.

 For $t\in \C$, let $y_t\in \End^{\bullet}(\C^{n|n})_{\bar 1}=\sl(n|n)_{\bar 1}$ coincide with $x$ on all the basis vectors above except $v_{2a-1}$, and on $V_l$ for $l\geq 3$.
 Set $y_t(v_{2a-1}):=t w_1$. 
 
 Then $y_0=x$. For $t\neq 0$, the vector $v_0$ generates a $\C[y_t]$-submodule of $V_1\oplus V_2$ of dimension $2a+2b-1$ (with Jordan basis $v_0, \ldots, v_{2a-1}, tw_1, \ldots, tw_{2b-1}$), while the homogeneous vector $w_0-t^{-1}v_{2a-1}$ lies in $\ker(y_t)$. Hence $y_t\rvert_{V_1\oplus V_2}$ has Jordan blocks of sizes $2a+2b-1$ and $1$, as required.
\end{proof} 

\begin{example}
    Let $ \g=\mathfrak{spe}(3)$; here $G_{\bar 0}=SL_{3}$. We will show that in this case, $\overline{\mathcal{N}^{con}(\g_{\bar 1})}\neq  \mathcal{N}(\g_{\bar 1})$. For this, we will show that $\dim \mathcal{N}(\g_{\bar 1})=7$ and show that $ \mathcal{N}(\g_{\bar 1})$ possesses a subvariety $Y $ of dimension $7$ which does not intersect $\overline{\mathcal{N}^{con}(\g_{\bar 1})}$. 

    The computation of the dimension of $\mathcal{N}(\g_{\bar 1})$ follows from \cref{sec:invariants}: it is $3^2-2=7.$

    Let us now construct the variety $Y$.
    Recall that both $\mathcal{N}^{con}(\g_{\bar 1})$ and $\mathcal{N}(\g_{\bar 1})$ are invariant not only under the action of $G_{\bar 0}=SL_{3}$ but under the action of $GL_{3}$. 
    So in order to construct $Y$, we exhibit an element $x\in \mathcal{N}(\g_{\bar 1})$ such that $x\notin \mathcal{N}^{con}(\g_{\bar 1})$ and $\dim GL_{3}.x=7$; we then set $Y:=GL_{3}.x$ and we will be done.

Let $V=\C^{3|3}$ and denote by $B: V\otimes V\to \Pi \C$ the standard (super-)symmetric bilinear form on $V$.
    Consider $x \in \mathfrak{spe}(3)_{\bar 1}$ which has two mutually orthogonal Jordan blocks of dimensions $2, 4$ on $V$. Let $(x^rv'_1)_{r=0}^{1}$, $(x^rv_2)_{r=0}^{3}$ be the homogeneous bases of the two Jordan blocks respectively, so that $\bar{v}'_1=\bar 1$, $\bar{v}_2=\bar 0$, and the only non-zero pairings of vectors in these bases are $$B(xv'_1, v'_1)=B(v'_1, xv'_1)=1, \;\; B(x^rv_2,x^{3-r}v_2)=(-1)^{r(r+1)/2} \text{ for any } r.$$ Such bases exist due to \cite[Lemma 7.4.2]{ES2026balanced}{.}

    By \cref{lem:sp_even_sized_Jordan_blocks_descr}, \cref{lem:sp_nilp_orbits} we conclude that $x\in \mathcal{N}(\g_{\bar 1})$. Furthermore, $J\rk(x)=-1\neq 0$ so $x\notin \mathcal{N}^{con}(\g_{\bar 1})$ by \cref{lem:aux_sl_n_n_conical_suff}, \cref{lem:sp_nilp_orbits}. We will now show that the {centralizer} $\frak{c}_{\gl_3}(x)$ of $x$ has dimension $2$, from which we will derive $\dim GL_{3}.x = 7$ as required.

  An element $a\in \frak{c}_{\mathfrak{pe}(3)_{\bar 0}}(x)=\frak{c}_{\gl_3}(x)$ is determined by its action on {$v'_1$ and $v_2$}. Since $a\in \frak{c}_{\gl_3}(x)$, we may write $a.v'_1=\alpha v'_1+\beta x^{3} v_2$ for some $\alpha, \beta\in \C$. Now, $$-\alpha=B(xv'_1, -a.v'_1)=B(a.xv'_1, v'_1)=B(\alpha xv'_1, v'_1)=\alpha,$$
  so $\alpha=0$. Let us write $a.v_2=\beta' xv'_1+\alpha_0 v_2 + \alpha_1 x^2v_2$. Since $B(a.v_2, v'_1)=-B(v_2, a.v'_1)$, we have: $\beta'=-\beta$. Moreover, for $r=0,1$ we have \begin{align*}
      \alpha_r&=\alpha_r B(v_2, x^{3}v_2)=B(v_2, {x^{3-2r}}a.v_2)\\
      &=-B(a.v_2, {x^{3-2r}}v_2)=-B(\alpha_r x^{2r}v_2, {x^{3-2r}}v_2)=-(-1)^r\alpha_r 
  \end{align*}
  so $\alpha_r=0$ for even $r$. The requirement $a\in \frak{c}_{\mathfrak{pe}(3)_{\bar 0}}(x)$ yields no additional conditions on the coefficients $\beta, \alpha_{1} $, so $\dim \frak{c}_{\gl_3}(x) =  2$.

\end{example}
We conjecture that one can refine this method to show that $\overline{\mathcal{N}^{con}(\g_{\bar 1})}\neq  \mathcal{N}(\g_{\bar 1})$ for $\g=\mathfrak{spe}(n)$ with $n\geq 5$.

\printbibliography

\end{document}